\documentclass[11pt]{article}
\usepackage[a4paper]{geometry}

\RequirePackage[OT1]{fontenc}
\usepackage[utf8]{inputenc}
\usepackage[affil-it]{authblk}
\RequirePackage{amsmath,amsthm,mathtools,amssymb,dsfont}
\mathtoolsset{showonlyrefs}
\RequirePackage[colorlinks,citecolor=blue,urlcolor=blue]{hyperref}
\usepackage[dvipsnames]{xcolor}
\usepackage{graphicx} 
\usepackage{caption,subcaption}
\usepackage{float}

\RequirePackage[authoryear]{natbib}

\numberwithin{equation}{section}
\theoremstyle{plain}
\newtheorem{theorem}{Theorem}[section]
\newtheorem{lemma}[theorem]{Lemma}

\newtheorem{proposition}[theorem]{Proposition}
\theoremstyle{definition}

\theoremstyle{remark}
\newtheorem{remark}[theorem]{Remark}

\newcommand{\Po}{\mathbb{P}_{\pi_0,P_0}}
\newcommand{\Pp}{\mathbb{P}_{\pi, P}}
\newcommand{\E}{\mathbb{E}}

\newcommand{\Z}{\mathbf{Z}_n}
\newcommand{\e}{\mathbf{e}_n}
\newcommand{\hz}{\widehat{\mathbf{z}}_n}

\newcommand{\A}{\mathbf{A}_{n\times n}} 
\renewcommand{\a}{\mathbf{a}_{n\times n}}
\newcommand{\An}{\mathcal{A}^{n\times n}} 

\newcommand{\Diag}{\mathrm{Diag}}
\newcommand{\pen}[1]{\mbox{pen}(#1)}

\newcommand{\n}[2]{n_{#1#2}}
\newcommand{\na}[1]{n_{#1}}
\renewcommand{\o}[2]{o_{#1#2}}

\newcommand{\Qk}[2]{Q_{\textsc{ml},#1}(#2)}
\newcommand{\Lk}[2]{L_{\textsc{ml},#1}(#2)}

\newcommand{\1}{\mathds{1}} 

\newcommand{\R}{\mathbb{R}}

\newcommand{\sma}{s_{\max}}
\newcommand{\kma}{k_{\max}}

\DeclareMathOperator*{\argmax}{argmax}  

\newcommand{\kBIC}{\widehat{k}_{\textsc{kBIC}}}
\newcommand{\kBICelbo}{\widehat{k}_{\textsc{kBICelbo}}}
\newcommand{\kBICsc}{\widehat{k}_{\textsc{kBICsc}}}

\providecommand{\keywords}[1]{\textit{Keywords:} #1}

\begin{document}

\title{
Sharp penalization for stochastic block model order estimation}

\author[1]{Andressa Cerqueira}
\author[2]{Florencia Leonardi}
\author[3]{Catherine Matias}

\affil[1]{Departamento de Estatística, Universidade Federal de S\~ao Carlos}
\affil[2]{Instituto de Matem\'atica, Estat\'istica e Ciência da Computação, Universidade de S\~ao Paulo}
\affil[3]{Sorbonne Université, Université Paris Cité, Centre National de la Recherche Scientifique, Laboratoire de Probabilités, Statistique et Modélisation, LPSM, F-75005 Paris, France}

\date{\today}

\maketitle

\begin{abstract}
We improve recent results on model selection for the stochastic block model, based on penalized maximum likelihood. Our ameliorations are in three directions: first we show that the penalized maximum likelihood estimator for the number $k$ of communities, with penalty of order $k^3\log n$ (where $n$ is the number of nodes), is strongly consistent. Compared to  recent results in the literature, this 
lowers the penalty function  to $O(\log n)$ and more precisely to a penalty that is only a factor $k$ greater than that of the classical Bayesian Information Criterion (BIC).  
Second, we prove the almost sure convergence of the estimator in the unbounded case, that is when the size of the candidate set is allowed to grow with the sample size. And third, we enlarge 
the graphs density range 
where the consistency  results apply, only requiring divergent degree regime without a specific lower bound for the mean degree, as it was usual in the literature until now. 
\end{abstract}

\keywords{
Bayesian Information Criterion, 
model selection, 
penalized maximum likelihood}


\section{Introduction}

Networks are by now a routine data type in many areas such as social sciences, biology or computer
science, and one question that may be asked of a network is whether its nodes can be grouped
into a small number of homogeneous classes. The Stochastic Block Model (SBM), introduced
by \cite{holland1983} and studied from a statistical viewpoint since \cite{nowicki2001}, is the
canonical probabilistic model for this situation. Every node in a  set $[n]=\{1,\dots,n\}$ carries a latent label in a finite
set $[k]$ and, conditionally on the labels, the edges are drawn independently with a probability
that depends only on the pair of labels involved. In spite of its simplicity, the SBM produces
assortative, disassortative and core-periphery structures, and it has become the reference model
against which community detection procedures are calibrated \citep[see][for a survey]{abbe2018}.

Most of the theory available for the SBM is developed \emph{at a known order}: the number of 
communities $k_0$ is treated as given, and the object of study is the recovery of the labels or
the estimation of the connectivity matrix. In practice $k_0$ is unknown and has to be inferred
from the single adjacency matrix that is observed. This is a model selection problem with a 
feature that makes it different from the classical i.i.d.\ setting: the observed
likelihood is a mixture over the $k^n$ possible label configurations, so that neither the
likelihood nor its maximizer is available in closed form. 

Consistent estimators for the number of communities of the SBM  and  some of its extensions can be divided into two main types:
(i) penalized-likelihood based methods, including the Krichevsky-Trofimov 
estimator~\citep{CL20,C23_KT_DCSBM},  penalized maximum likelihood with larger-than-BIC-like penalties
\citep{wang2017likelihood,Hu_etal_20}, a pseudo-likelihood ratio approach combined with binary
segmentation~\citep{Ma_etal_21} and (in a related context)  regularized network embedding \citep{Ren_etal_23};
(ii) spectral methods, either relying on the Bethe Hessian matrix
\citep{Le_Levina_22,Hwang_etal_24} 
or on ratios of eigenvalues
\citep{Jin_etal_23}. Two further families should be mentioned. First, cross-validation procedures split
the network either by nodes \citep{Chen2028_NCV} or by edges \citep{Tianxi2020_ECV} and select the
order minimizing a predictive loss. They are simple and perform well empirically, but the
available consistency guarantees are essentially one-sided (the estimator does not underestimate the order). Second, Bayesian
criteria integrate the complete-data likelihood against a prior: this is the idea behind the
Integrated Classification Likelihood \citep{biernacki2000,daudin2008}, its exact version for
conjugate priors \citep{come2015} and, with a Krichevsky-Trofimov mixture prior, the estimator of
\cite{CL20}. Finally, sequential testing procedures based on the largest eigenvalue of a
centred and scaled adjacency matrix \citep{lei2016} provide an altogether different route.

The literature on order estimation, from Markov chains \citep{CS_BIC_Markov,vanHandel}
to hidden Markov models \citep{gassiat2003}, has consistently shown that what matters in penalized approaches is the
\emph{minimal} penalty: among the penalties that prevent overestimation, the smallest one
minimizes the probability of underestimation and hence the risk at moderate sample sizes. In this
sense, the penalties used in \cite{wang2017likelihood} and \cite{Hu_etal_20}, which are of order
$k^2 n\log n$, are far from optimal: they exceed by a factor $n$ the order of magnitude that a
dimension count suggests, namely $k^2\log n$. The simulations of Section~\ref{sec:simulations}
show that this is not a purely theoretical concern: with a penalty of that size, the estimated
order collapses to $\hat k=1$ over the whole range of parameters we consider. 
A second recurrent restriction is that the maximization
defining the estimator is almost always restricted to $k\leq \kma$ for a known upper bound
$\kma$. Such an assumption is convenient in the proofs as it makes uniformity over $k$ free, but hard to justify in practice.
A third one is the sparsity regime. Consistency has been established mostly in
the dense regime (where average degree is proportional to $n$) and in a sparse regime with average degree $\Omega(\log n)$, which is the
threshold for exact recovery of the labels \citep{abbe2015exact,mossel2016}. This is the case, for
instance, of the results by~\cite{wang2017likelihood} and \cite{Hu_etal_20}.

In this article, we prove that 
a penalty of order $k^3\log n$, being only a factor $k$ greater than BIC and with the same order of magnitude with respect to (wrt) $n$, is enough to make
the penalized likelihood estimator strongly consistent. Moreover, we do so without any of the
three restrictions above. More precisely, our contributions are the following:
\begin{enumerate}
\item \emph{A penalty of order $k^3\log n$.} We work with
$\pen{k,n}=\sum_{i=1}^k(i(i+2)+\epsilon)\log n$, for $\epsilon>0$, which is $\tfrac13 k^3\log n(1+o(1))$ and is
therefore of strictly smaller order than the $O(n\log n)$ penalty  of \cite{wang2017likelihood} and $O(n\log k)$ of \cite{Hu_etal_20} on any finite order interval (where those works prove consistency). For a fixed order $k$, it is of the same order $\log n$ as the classical BIC penalty, with a different constant.
\item \emph{No upper bound on the order.} The maximization in defining our estimator \eqref{khat} is carried out over the
whole range $1\leq k\leq n$. This is in sharp contrast with the finite range optimization in \cite{wang2017likelihood}. There, the quantities $N_{K'}$ appearing in the proof of Corollary 2.8 that depend on a number of communities $K'>k_0$ are considered constant wrt $n$, implying that the optimization is done up to some $\kma$. Besides, \cite{Hu_etal_20} consider optimization up to $o((n/\rho_n)^{1/2})$; see the assumptions on $k$ in Theorem 4 and Corollary 5 in that reference.
\item \emph{A weak sparsity assumption.} We only require an average degree diverging arbitrarily slowly. In other words, 
denoting $\rho_n$ the sparsity factor in the connectivity matrix, we only assume $n\rho_n\to\infty$ (semi-sparse regime), while 
 the usual assumption is $n\rho_n\gtrsim\log n$ (sparse regime).
\item \emph{Strong consistency.} We prove that our estimator 
is equal to the true order $k_0$ eventually almost surely, and not
merely with probability tending to one.
\end{enumerate}

The article is organized as follows.
Section~\ref{defs} introduces the setting and states the main result.
In Sections~\ref{sec:underfitting} and \ref{sec:overfitting}, we develop the proofs techniques for non-underestimation and non-overestimation, respectively. Finally, Section~\ref{sec:simulations} illustrates the performance of our estimator, comparing it with other approaches in the literature. 
We conclude with a discussion in Section~\ref{sec:discussion}. Appendix~\ref{sec:appendix} contains the technical proofs for the non-underestimation.

\section{Model selection for the stochastic block model}\label{defs}

The SBM with $k$ communities is a probability model for a random 
graph, where $n$ denotes the number of nodes, (i) the latent variables $\Z=(Z_1,\dots,Z_n)$ 
are independent and identically distributed labels  over the set $[k]$ of clusters;  and (ii) the distribution of the adjacency matrix $\A\in \An \subset \{0,1\}^{n\times n}$, conditioned on the values of 
the latent variables 
$\Z$, is a product measure of Bernoulli  distributions whose 
parameters depend only on the nodes' labels. 
Here, $\An $ denotes the set of adjacency matrices of a simple graph, which means symmetric binary matrices with zero entries on the diagonal.
More formally, there exists 
a probability distribution over $[k]$, denoted by $\pi=(\pi_1,\dots,\pi_{k})
$, and a symmetric probability matrix  $P \in [0,1]^{k\times k}$ (a connectivity matrix) such that for each integer $n$, 
the distribution of $\A$ given $\Z$ is  
\begin{equation}\label{def-prob}
\begin{split}
\Pp(\A\mid \Z) &=  \prod_{1\leq a\leq b\leq k} \!\!P_{ab}^{\o{a}{b}} (1-P_{ab})^{\n{a}{b}-\o{a}{b}}, \\
\text{and } \qquad 
\Pp( \Z) &= \prod_{a=1}^k \pi_a^{n_a}, 
\end{split}
\end{equation}
where the counters $n_a=n_a(\Z)$, $\n{a}{b}=\n{a}{b}(\Z)$ and $\o{a}{b}=\o{a}{b}(\Z,\A)$ are given by
\begin{equation}
\label{eq:counters}
\begin{split}
n_a(\Z) &= \sum\limits_{i=1}^n \1\{Z_i=a\} , \qquad\quad 1 \leq a \leq k,\\
\n{a}{b}(\Z) &=\begin{cases}
n_a(\Z)n_b(\Z),& 1 \leq a <  b \leq k,\\
\frac{1}{2} n_a(\Z)(n_a(\Z)-1), & 1 \leq a=b \leq k,
\end{cases}
\end{split}
\end{equation}
and  
\begin{equation*}
\o{a}{b}(\Z,\A) =  
\begin{cases}
\sum\limits_{1\leq i, j\leq n} \1\{Z_i=a,Z_j=b\}A_{ij}, &1 \leq a <  b \leq k, \\
\sum\limits_{1\leq i < j\leq n} \1\{Z_i=a,Z_j=b\}A_{ij}  ,&1 \leq a = b \leq k.
\end{cases}
\end{equation*}
By convention, we let $0^0=1$ in~\eqref{def-prob} when some of the parameters are 0. 
The \emph{order} of the SBM is defined as the smallest integer $k$ for which~\eqref{def-prob} holds for a $k\times k$ symmetric matrix $P$ with no two equal rows (or columns). 

In the following, we use the classical parametrization $P = \rho_n S$ for some matrix  $S$ with entries  upper bounded and not depending on $n$;  and the sparsity parameter $\rho_n$ being either equal to 1  (dense regime, implying that $S=P$ has entries in $[0,1]$)  or going to zero at a rate  such that $n\rho_n\to \infty$ (semi-sparse regime).

The parameter set for an SBM with $k$ communities is denoted
\begin{equation*}
\begin{split}
\Theta^k=&\{ (\pi,P) \in (0,1]^k\times [0,1]^{k\times k} ; \pi_a>0\; \forall a\in [k], \;\sum_{a\in [k]} \pi_a =1, P \text{ symmetric}\}. 
\end{split}    
\end{equation*}

For fixed label vector $\e\in[k]^n$ and observed matrix $\A\in \An$, the maximization of the complete-data  likelihood $\Pp(\Z=\e,\A)$ over
$\Theta^k$ is explicit and obtained by differentiating the product of~\eqref{def-prob} with respect to $P$ and $\pi$. In this way, we obtain the complete-data maximum likelihood estimators
\begin{equation}
\label{eq:mle_explicit}
\widehat P_{ab}(\e,\A) = \frac{\o{a}{b}(\e,\A)}{\n{a}{b}(\e)},
\qquad
\widehat \pi_a(\e) = \frac{\na{a}(\e)}{n},
\qquad 1\leq a\leq b\leq k ,
\end{equation}
and the identity
\begin{equation}
\begin{split}
\label{eq:maxlik}
\sup_{(\pi,P)\in \Theta^{k}} &\Pp(\Z=\e, \A)\\
& = \prod_{1\leq a\leq b\leq k} \!\!{\widehat P}_{ab}^{\o{a}{b}(\e,\A)} (1-\widehat P_{ab})^{\n{a}{b}(\e)-\o{a}{b}(\e,\A)}\prod_{a=1}^{k} \widehat \pi_a^{\na{a}(\e)}.
\end{split}
\end{equation}
The likelihood of the model is given by
\begin{equation*}
\Pp(\A) = \sum_{\e\in[k]^n} \Pp(\Z=\e, \A)
\end{equation*}
and we define the \textit{penalized maximum likelihood estimator} of the model order by 
\begin{equation}\label{khat}
\kBIC(\A)= \argmax\limits_{1\leq k\leq n}\Bigl\lbrace \log \sup_{(\pi,P)\in \Theta^{k}}\Pp(\A)  - \pen{k,n}\Bigr\rbrace.
\end{equation}

We denote our estimator as $\textsc{kBIC}$ as we will later use a penalization of the order $k$ times the BIC penalty (up to a constant factor).
We establish the strong consistency of $\kBIC(\A)$, which means that $\kBIC(\A)$ equals the true order $k_0$, eventually almost surely as $n\to\infty$.

\begin{theorem}\label{thm:main}
Let  $(\Z,\A)$ be a SBM of order $k_0$ with parameters $(\pi,\rho_n S)\in \Theta^{k_0}$, where $\rho_n n\to \infty$. 
Assume that $S$ has no two equal rows and bounded entries ($S_{ab}\le \sma,$ for all $a,b\in [k_0]$).
Fix some $\epsilon >0$ and let 
\[
\pen{k,n} = \sum_{i=1}^k \left( i(i+2)+ \epsilon\right)\log n.
\]
Then we have that
\[
 \kBIC(\A) = k_0 
\]
eventually almost surely as $n\to\infty$. 
\end{theorem}

The proof of Theorem~\ref{thm:main} is divided into two parts. We first prove in Theorem~\ref{theo:underfitting} that the estimator  \eqref{khat} does not underestimate $k_0$. That is, we prove that the event $\kBIC(\A) $ $< k_0$ does not occur eventually almost surely as $n\to\infty$.  This proof follows more or less the same arguments as the consistency of the Krichevsky-Trofimov estimator in \citet{CL20}, except that we do not  rely  on  the usually assumed hypothesis that the limiting function of the normalized maximum likelihood is convex. Indeed, that assumption does not hold in general (see more details in Remark~\ref{rem:not_convex}). So, here we provide an argument that completes the results in previous works, such as \citet{wang2017likelihood,Hu_etal_20, CL20,Lucie}, that assumed this convexity always holds. 
Then we establish in Theorem~\ref{thm:non_overestimation} that $\kBIC(\A)$ does not overestimate $k_0$ eventually almost surely. This proof is the most striking and original contribution of our work. It relies on the arguments of the method of types from information theory
\citep{CS_tutorial,CS_BIC_Markov}, that to our knowledge, were never applied in complex dependency settings beyond the Markov chain  case.

We now give the short argument that deduces Theorem~\ref{thm:main} from these two statements.

\begin{proof}[Proof of Theorem~\ref{thm:main}]
Fix $\epsilon>0$ and write
\begin{equation}
    \label{eq:diff_d}
d(k)=\sum_{i=1}^{k}\bigl(i(i+2)+\epsilon\bigr),
\qquad\text{so that}\qquad
\pen{k,n}=d(k)\log n .
\end{equation}
We want to prove that 
\[
\kBIC(\A)\;\notin [1,k_0)\cup (k_0,n],
\]
with probability one for all $n$ large enough;  that is $\kBIC(\A)=k_0$ eventually almost surely as $n\to\infty$.
First the non-underestimation of $k_0$ corresponds to $\kBIC(\A)\;\notin [1,k_0)$ eventually almost surely as $n\to\infty$. 
We observe that 
\[
\frac{\pen{k,n}}{\rho_n n^2}\;\xrightarrow[n\to\infty]{}\;0,  
\]
simultaneously for all $k\in [1,k_0]$, as in this case $d(k)$ remains bounded   and  $n\rho_n\to \infty$. 
The hypothesis of Theorem~\ref{theo:underfitting} is therefore satisfied for every $k\leq k_0$, and
consequently $\kBIC(\A)\notin[1,k_0)$ eventually almost surely. 
Second, non-overestimation of $k_0$ corresponds to  $\kBIC(\A)\;\notin (k_0, n]$ eventually almost surely as $n\to\infty$ and this result is given  by Theorem~\ref{thm:non_overestimation}. 
Then we conclude that 
$\kBIC(\A)=k_0$ eventually almost surely as $n\to\infty$. 
\end{proof}

\begin{remark}
\label{rem:size_penalty}
Since $\sum_{i=1}^k i(i+2)=\tfrac13 k^3+\frac{3}2k^2+\tfrac{7}{6}k$, the penalty of
Theorem~\ref{thm:main} satisfies $\pen{k,n}=\bigl(\tfrac13 k^3+O(k^2)\bigr)\log n$. For a fixed
order, it is thus of the classical BIC order $\log n$, and it is smaller by a factor of order $n$
than the penalty $\lambda k(k+1)n\log n/2$ of \cite{wang2017likelihood}. 
\end{remark}

\begin{remark}
The role of $\epsilon>0$ is only to make convergent the series appearing in the last display of~\eqref{eq:summable_bound}  in the proof of Theorem~\ref{thm:non_overestimation}. Any penalty of the form
$\pen{k,n}=d(k)\log n$ with $d(k)-d(k_0)\geq \bigl(\sum_{i=k_0+1}^{k}i(i+2)\bigr)+\epsilon$ for
$k>k_0$ would do. Taking $\epsilon=0$ leads to a rate $n^{-1}$ for the probability of overestimation and in this case, we can obtain consistency in probability, instead of eventual almost sure convergence. 
\end{remark}


\section{Non-underfitting}\label{sec:underfitting}

In this section, we establish the non-underfitting result, showing that the proposed estimator $\kBIC$ does not underestimate the true number of communities $k_0$. To establish this result, it suffices to assume that the penalty term is asymptotically negligible relative to the order of the expected number of edges, which scales as $\rho_n n^2$, uniformly over all candidate models with no more than $k_0$  communities.

\begin{theorem}\label{theo:underfitting}
Let  $(\Z,\A)$ be a SBM of order $k_0$ with parameters $(\pi,\rho_n S)\in \Theta^{k_0}$ and $\rho_n n \to \infty$. 
Let $\kBIC(\A)$ be defined by \eqref{khat}.  Assume that $S$ has no two equal rows and bounded entries ($S_{ab}\le \sma,$ for all $a,b\in [k_0]$). 
If 
\[
\lim_{n \rightarrow \infty} \; \max_{k\in [k_0]}\dfrac{\pen{k,n}}{\rho_n n^2} = 0
\]
then
\[
\kBIC(\A) \notin [1, k_0)
\]
eventually almost surely as $n\to\infty$. 
\end{theorem}

\begin{proof}
To prove that $\kBIC(\A)$ does not underestimate $k_0$, it is enough to show that for all $k < k_0$, we have 
\begin{equation}\label{diffqk}
\begin{split}
 \frac{1}{\rho_n n^2}\sup_{(\pi,P)\in \Theta^{k_0}}&\log\;\Pp(\A) - \frac{\pen{k_0,n}}{\rho_n n^2} \\
& >   \frac{1}{\rho_n n^2}\sup_{(\pi,P)\in \Theta^{k}}\log\;\Pp(\A)  - 
\frac{\pen{k,n}}{\rho_n n^2}
\end{split}    
\end{equation}
eventually almost surely as $n\to\infty$.
Observe that, by assumption,
\[
\lim_{n \rightarrow \infty}\dfrac{\pen{k_0,n}-\pen{k,n}}{\rho_n n^2} = 0,
\]
so for \eqref{diffqk} it sufficies to show that
\begin{equation}\label{eq:lim_phat}
 \liminf_{n \rightarrow \infty}\dfrac{1}{\rho_n n^2 } \log\left(\frac{\sup_{(\pi,P)\in \Theta^{k_0}}\Pp(\A)}{\sup_{(\pi,P)\in \Theta^{k}}\Pp(\A)}\right) > 0,
\end{equation}
almost surely.
 Observe that
\begin{equation*}
\begin{split}
\sup_{(\pi,P)\in \Theta^{k_0}}\Pp(\A) &=\sup_{(\pi,P)\in \Theta^{k_0}}\sum_{\e\in[k_0]^n}\Pp(\e,\A) \\
&\geq \sup_{(\pi,P)\in \Theta^{k_0}}\Pp(\Z,\A)
\end{split}
\end{equation*}
and
\begin{equation*}
\begin{split}
\log\sup_{(\pi,P)\in \Theta^{k}}\Pp(\A) &=\log \sup_{(\pi,P)\in \Theta^{k}}\sum_{\e\in[k]^n}\Pp(\e,\A) \\
&\leq \log\sup_{(\pi,P)\in \Theta^{k}}\Pp(\hz(k),\A) + n\log(k), 
\end{split}
\end{equation*}
where 
\begin{equation}\label{eq:hat_zk}
\hz(k) = \argmax\limits_{\e \in [k]^n}\left\lbrace \sup_{(\pi,P)\in \Theta^{k}}\Pp(\e,\A) \right\rbrace .
\end{equation}
Thus, it is enough to prove that almost surely 
\begin{equation}
\label{main-ineq-under}
\liminf_{n \rightarrow \infty}\dfrac{1}{\rho_n n^2 } \log\left(\frac{\sup_{(\pi,P)\in \Theta^{k_0}}\Pp(\Z,\A)}{\sup_{(\pi,P)\in \Theta^{k}}\Pp(\hz(k),\A)}\right) > 0,
\end{equation}
as $n\log k/\rho_nn^2 \to0$ as $n\to\infty$. \\
For $k=k_0-1$, previous results for this lower bound can be found in 
Lemmas~7 and~8 from \cite{CL20}, see also Proposition 3 in~\cite{Lucie}. But both articles rely on a convexity property of  a limiting function, erroneously claimed to hold in \citet[Proof of Lemma A.2, the function is denoted $G_1$ in that reference]{wang2017likelihood}. This  implies  that the non-underestimation of the corresponding estimators remained in fact open until now. We prove the strict inequality~\eqref{main-ineq-under} without using the convexity argument, so correcting the previous results in \citet{wang2017likelihood, CL20,Lucie}. 
The proof divides in two cases,  dense and semi-sparse regimes, and both can be found in Appendix~\ref{sec:appendix}.
Thus for $k=k_0-1$ the result \eqref{eq:lim_phat} holds.

Now let $k < k_0-1$. As the maximum likelihood function is a non-decreasing function of the order of the model and  $[k]^n\subset [k_0-1]^n$, we have that $\sup_{(\pi,P)\in \Theta^{k}}\Pp(\hz(k),\A) \le \sup_{(\pi,P)\in \Theta^{k_0-1}}\Pp(\hz(k_0-1),\A)$. This, combined with the same argument as above, gives 
\begin{equation*}
\begin{split}
\liminf_{n \rightarrow \infty}\dfrac{1}{\rho_n n^2 } &\log\left(\frac{\sup_{(\pi,P)\in \Theta^{k_0}}\Pp(\Z,\A)}{\sup_{(\pi,P)\in \Theta^{k}}\Pp(\hz(k),\A)}\right)\\
& \geq \liminf_{n \rightarrow \infty}\dfrac{1}{\rho_n n^2 } \log\left(\frac{\sup_{(\pi,P)\in \Theta^{k_0}}\Pp(\Z,\A)}{\sup_{(\pi,P)\in \Theta^{k_0-1}}\Pp(\hz(k_0-1),\A)}\right)\\
&> 0
\end{split}
\end{equation*}
almost surely when $n\to\infty$.
This finishes the proof of Theorem~\ref{theo:underfitting}.
\end{proof}


\section{Non-overfitting}\label{sec:overfitting}

In this section, we establish the non-overfitting result, showing that the proposed estimator $\kBIC$ does not overestimate the true number of communities $k_0$.  Unlike the non-underfitting case, the specific form of the penalty term plays a crucial role in establishing this result. This proof relies on the method of types, a technique widely used in information theory~\citep{CS_tutorial,CS_BIC_Markov}, which is used to establish Lemma~\ref{lema-csiszar} and Lemma~\ref{lemma-types}.

\begin{theorem}\label{thm:non_overestimation}
Let  $(\Z,\A)$ be a SBM of order $k_0$ with parameters $(\pi,\rho_n S)\in \Theta^{k_0}$, where $n\rho_n \to \infty$. Fix some $\epsilon >0$ and let 
\[
\pen{k,n} = \sum_{i=1}^k \left( i(i+2)+ \epsilon\right)\log n
\]
and $\kBIC(\A)$ be defined by \eqref{khat}.  
Then 
\[ \kBIC(\A)\notin (k_0, n]\]
eventually almost surely when $n\to\infty$.
\end{theorem}

\begin{proof}[Proof of Theorem~\ref{thm:non_overestimation}]
In this proof only, we denote the true parameter value $(\pi_0,\rho_n S_0)\in \Theta^{k_0}$ for notational clarity. 
Let $k>k_0$ and define the event 
\[
\mathcal B^k_n = \left\{  \kBIC(\A) = k \right\}.
\]
Observe that if $\mathcal B^k_n$ holds, then by definition we have that 
\begin{equation*}
\begin{split}
\Po(\A) & \leq \sup_{(\pi,P)\in \Theta^{k_0}}\Pp(\A)\\
&\leq \sup_{(\pi,P)\in \Theta^{k}}\Pp(\A) n^{-d(k)+d(k_0)}, 
\end{split}
\end{equation*}
with $d(k)$ defined by~\eqref{eq:diff_d}.
Then
\begin{align}
\Po(\mathcal B^k_{n}) &= \sum_{\a\in \mathcal B^k_n}\Po(\A=\a) \nonumber  \\
\leq & n^{-d(k)+d(k_0)}\sum_{\a\in \mathcal B^k_n}\sup_{(\pi,P)\in \Theta^{k}}\Pp(\A=\a) \nonumber  \\
=&  n^{-d(k)+d(k_0)}\sum_{\a\in \mathcal B^k_n}\sup_{(\pi,P)\in \Theta^{k}}\Big( \sum_{\e\in [k]^n}\Pp(\Z=\e,\A=\a)\Big) \nonumber \\
\leq & n^{-d(k)+d(k_0)}\sum_{\a\in \An}\sum_{\e\in [k]^n}\sup_{(\pi,P)\in \Theta^{k}}\Pp(\Z=\e,\A=\a). 
\label{main-display-over}
\end{align}
So, to conclude the proof, we need an upper bound for
\begin{equation*}
\sum_{\a\in \An}\sum_{\e\in [k]^n}\sup_{(\pi,P)\in \Theta^{k}}\Pp(\Z=\e,\A=\a).
\end{equation*}
By combining~\eqref{eq:mle_explicit} and~\eqref{eq:maxlik}, the supremum has an explicit expression given by 
\begin{equation}\label{eq:relation_Qml2}
\sup_{(\pi,P)\in \Theta^{k}} \Pp(\Z=\e,\A=\a)
 \prod_{1\leq a\leq b \leq k} \Bigl(\frac{o_{ab}}{n_{ab}}\Bigr)^{o_{ab}}\Bigl( 1-\frac{o_{ab}}{n_{ab}}\Bigr)^{n_{ab} -o_{ab}} \prod_{a=1}^{k} \Bigl(\frac{\na{a}}{n}\Bigr)^{\na{a}} , 
\end{equation}
where for simplicity we write $n_{ab}= n_{ab}(\e)$, $o_{ab}= o_{ab}(\e,\a)$ and  $n_{a}= n_{a}(\e)$.
To successfully bound this expression, we use an approach grounded on the method of types, largely used in information theory and brought to the statistical literature in particular by Csisz\'ar and Shields \citep[see for e.g.][]{CS_tutorial,CS_BIC_Markov}.\\
In order to upper bound \eqref{eq:relation_Qml2}, we observe that the expression in the right-hand side depends on $\a$ and $\e$ only through the counters $((n_{a}(\e))_{1\le a\le k}, ( \o{a}{b}(\e,\a))_{1\le a\leq b\le k})$. 
So, we define the \emph{type} of the pair $(\e,\a)$ as the vector 
\begin{equation}
\label{eq:type}    
(\eta, o) = ((n_{a}(\e))_{1\le a\le k}, ( \o{a}{b}(\e,\a))_{1\le a\leq b\le k}).
\end{equation}
Observe that the possible vectors $(\eta, o)\in \{0,\dots, n\}^k\times \{0,\dots, n^2\}^{k(k+1)/2}$ that are a type of some adjacency matrix $\a\in \An$ and community vector $\e\in [k]^n$ of a SBM must satisfy the following restrictions: the $\eta$'s sum to $n$, i.e. $\sum_a \eta_a=n$; 
and the counters $\o{a}{b}(\e,\a)$ are upper bounded by the total number of edges $\eta_{ab}$ between clusters $a$ and $b$, i.e. 
$ \o{a}{b}(\e,\a) \leq \eta_{ab}\leq n^2$, where  
\[
\eta_{ab} =\begin{cases}
    \eta_a \eta_b, & 1\le a\neq b \le k\\
    \eta_a(\eta_a-1)/2, & 1\le a = b \le k . 
\end{cases}
\]

For any integer $k$, the class of all adjacency matrices $\a\in \An$ and community vectors $\e\in [k]^n$ sharing the same type $(\eta, o)$   
is defined as 
\begin{equation}
    \label{eq:T_def}
    \mathcal{T}_{(\eta,o)}^{n,k} =\{(\e,\a)\in [k]^n\times\An ; \na{a}(\e)=\eta_a  \text{ and } \o{a}{b}(\e,\a)=o_{ab},  \forall a,b\in [k]\}.
\end{equation}
With this definition at hand, we obtain 
\begin{equation}\label{eq:relation_Qml}
\begin{split}
\sum_{\a\in \An}\sum_{\e\in [k]^n}\sup_{(\pi,P)\in \Theta^{k}}\Pp(\Z=\e,\A=\a)
&= \sum_{(\eta, o)} |\mathcal{T}_{(\eta,o)}^{n,k}| \Lk{k}{\eta, o},
\end{split}
\end{equation}
with
\begin{equation*}
\Lk{k}{\eta,o} =  \prod_{1\leq a\leq b \leq k}  \left( \frac{ o_{ab}}{\eta_{ab}}\right)^{o_{ab}}\left( 1-\frac{o_{ab}}{\eta_{ab}}\right)^{(\eta_{ab} -o_{ab})}\prod_{a=1}^k \left( \frac{\eta_{a}}{n}\right)^{\eta_{a}}.
\end{equation*}
By Lemmas~\ref{lema-csiszar}, the cardinality of pairs of community vectors and adjacency matrices with same type satisfy 
\[
|\mathcal{T}_{(\eta,o)}^{n,k}| \leq  \frac{C^{k^2}\sqrt{k}}{\Lk{k}{\eta,o}}. 
\]
Moreover by  Lemma~\ref{lemma-types}, the cardinality of the different possible  types is bounded by 
\[
|\{(\eta,o) ; (\eta,o) \text{ is a type for some } (\e,\a)\in [k]^n\times\An  \} | \leq \widetilde C^{k^2}n^{k(k+1)+k-1}.
\]
The constants  $C,\tilde{C}$ above do  not depend on $n$ nor $k$. 
Then, 
\begin{equation*}
\begin{split}
\sum_{\a\in \An}\sum_{\e\in [k]^n} \sup_{(\pi,P)\in \Theta^{k}}\Pp(\Z=\e,\A=\a)&\leq 
 \bar C^{k^2}  \sqrt{k} \, n^{k(k+1)+k-1}\,.
\end{split}
\end{equation*}
Inserting this bound in~\eqref{main-display-over}, we obtain 
\begin{equation*}
\begin{split}
\Po(\mathcal B^k_{n}) 
\;\leq\;  \bar C^{k^2}  \sqrt{k} \, n^{-d(k)+d(k_0)} \,n^{k(k+2)-1} \,.
\end{split}
\end{equation*}
By \eqref{eq:diff_d}, we get 
\[
-d(k)+d(k_0)+k(k+2)-1 = 
-\sum_{i=k_0+1}^{k-1} (i(i+2) +\epsilon) -\epsilon  -1  , 
\]
where, by an abuse of notation, we assume the sum vanishes for $k=k_0+1$. Therefore, for $k=k_0+1$, we have 
\[
-d(k)+d(k_0)+k(k+2)-1 =   
-(1+\epsilon)
\]
and whenever $k>k_0+1$, 
\[
-d(k)+d(k_0)+k(k+2)-1 \leq -k^2 .
\]
Putting all this together, we obtain that 
\begin{equation}
\label{eq:summable_bound}
\begin{split}
\Po(\kBIC(\A) \in (k_0, n]) &= \sum_{k=k_0+1}^{n}\Po(\mathcal B^k_{n}) \\
& \leq \bar C^{(k_0+1)^2}\sqrt{k_0+1}\, n^{-1-\epsilon} + \sum_{k=k_0+2}^{n} \sqrt{k}\, (c n)^{-k^2}\\
&\leq \bar C^{(k_0+1)^2}\sqrt{k_0+1}\, n^{-1-\epsilon} + n^{-2}
\end{split}
\end{equation}
for $n$ large enough, with $c=\bar C^{-1}$ and using that $k_0+2\geq 3$. 
As this bound is summable in $n\geq 1$, that is
\[
\sum_{n=1}^\infty\Po(\kBIC(\A) \in (k_0, n]) < \infty
\]
the Borel-Cantelli lemma ensures 
$\Po\bigl(\kBIC(\A)\in(k_0,n]\ \text{infinitely often}\bigr)=0$. In other words, 
$\kBIC(\A)\notin(k_0,n]$ eventually almost surely as $n\to\infty$. This concludes the proof.
\end{proof}

In the next result, for a fixed vector of counts $(\eta, o)$ that is a type, we compute the  cardinality of the set $\mathcal{T}_{(\eta,o)}^{n,k}$ of realizations of the random variables $(\Z,\A)$ with those count values (i.e. with this type).

\begin{lemma}
\label{lema-csiszar}
For any $k\geq 1$, we have
\[
|\mathcal{T}_{(\eta,o)}^{n,k}| \leq   \frac{C^{k^2}\sqrt{k}}{\Lk{k}{\eta,o}},
\]
where $C>1$ is a constant not depending on $n$ nor $k$.
\end{lemma}

\begin{proof} 
Observe that, for fixed $(\eta,o)$, 
the number of possible  $(\e,\a)\in[k]^n \times \An$ 
with  $(\na{a}(\e))_a = \eta$ and $(\o{a}{b}(\e,\a))_{ab} = o$  is given by 
\[
|\mathcal{T}_{(\eta,o)}^{n,k}|= 
\binom{n}{\eta_1 \dots \eta_k}\prod_{1\leq a\leq b\leq k} \binom{\eta_{ab}}{ o_{ab}} = \binom{n}{\eta_1 \dots \eta_k}\prod_{1\leq a\leq b\leq k} \frac{\eta_{ab}!}{ o_{ab}!(\eta_{ab}- o_{ab})!}\,
\]
where we omit from the product the factors with $\eta_{ab}=0$. 
Recall Stirling's approximation
\[
m! =
\sqrt{2\pi m}
\left(\frac{m}{e}\right)^m
\exp\!\left(\frac{\theta_m}{12m}\right),
\qquad
0<\theta_m<1
\]
valid for $m\geq 1$. 
Using that $n=\eta_1+\dots+\eta_k$, we have that
\[
\frac{n!}{\eta_1! \dots \eta_k!} \leq e^{1/12}\sqrt{2\pi} 
\sqrt{\frac{n}{\eta_1 \dots \eta_k}}\exp\left( - \sum_{i=1}^k\eta_i \log\frac{\eta_i}{n}\right)
\]
and similarly 
\[
\frac{\eta_{ab}!}{o_{ab}!(\eta_{ab}-o_{ab})!} \leq e^{1/12}\sqrt{2\pi} \sqrt{\frac{\eta_{ab}}{o_{ab}(\eta_{ab}- o_{ab})}}\exp\left( - o_{ab} \log\frac{ o_{ab}}{\eta_{ab}}-(\eta_{ab}- o_{ab}) \log \frac{\eta_{ab} -  o_{ab}}{\eta_{ab}}\right)
\]
for all $1\leq a\leq b\leq k$ with $\eta_{ab}>0$, where the products $\eta_1 \dots \eta_k$ and 
$o_{ab}(\eta_{ab}-o_{ab})$ must be interpreted as the product of the positive factors only.
Under this convention, we obtain that $\eta_1 \dots \eta_k \geq \max(\eta_1,\dots,\eta_k) \geq n/k$ implying that 
\[
\sqrt{\frac{n}{\eta_1 \dots \eta_k}} \leq \sqrt{k}.
\]
Similarly, we have 
\[
\sqrt{\frac{\eta_{ab}}{ o_{ab}(\eta_{ab}-o_{ab})}} \leq \sqrt{2}.
\]
This leads us to the global bound
\[
\binom{n}{\eta_1 \dots \eta_k}\prod_{1\leq a\leq b\leq k} \frac{\eta_{ab}!}{o_{ab}!(\eta_{ab}-o_{ab})!} \leq \frac{ C^{k^2}\sqrt{k}}{\Lk{k}{\eta,o}}.\qedhere
\]
\end{proof}

\begin{lemma}\label{lemma-types}
The number of possible types $(\eta,o)\in \{0,\dots, n\}^k\times \{0,\dots, n^2\}^{k(k+1)/2}$ 
is upper bounded by $(2e)^{k-1} (1+n^2)^{k(k+1)/2} n^{k-1}$.
\end{lemma}

\begin{proof}
The number of possible $\eta$ vectors with constraint $\eta_1+\dots +\eta_k=n$ is upper bounded by 
\[
 \binom{n+k-1}{k-1} \leq \left( \frac{e(n+k-1)}{k-1}\right)^{k-1} \leq (2en)^{k-1}.
\]
On the other hand, for any pair $a,b\in[k]$, with $a\leq b$, the possible values for $o_{ab}$ belong to the integer interval $[0,\eta_{ab}]$, with $\eta_{ab}\leq n^2$. Therefore, the number of possible vectors $o$ for a given vector $\eta$ is upper-bounded by 
\[
\prod_{1\leq a\leq b\leq k} (1+ \eta_{ab}) \leq (1+ n^2)^{k(k+1)/2}.
\]
Then, the result follows. 
\end{proof}


\section{Simulations}\label{sec:simulations}

In this section, we study the performance of our estimator~\eqref{khat} using simulated data and  compare it with a range of existing methods based on different model selection criteria. A first group consists of likelihood-based methods, namely the  penalized maximum likelihood (PML) by \cite{wang2017likelihood}, the penalized profile likelihood, also known as corrected BIC (CBIC) by \cite{Hu_etal_20}. We also consider methods based on different principles. These include cross-validation-based methods, namely network cross-validation (NCV) by \cite{Chen2028_NCV} and edge cross-validation (ECV) by \cite{Tianxi2020_ECV}, as well as spectral methods, represented by the Bethe Hessian matrix criterion (BHMC) from \cite{Le_Levina_22}.

 Note that the likelihood-based estimators cannot be computed exactly and require to be approximated. 
More precisely, CBIC is based on the profile likelihood, which is the maximum likelihood when  the community assignment is treated as a fixed parameter. Its approximation is obtained by using an estimator $\hz(k)$ of the maximum community assignment and is given by   
\[
\hat k_{\textsc{CBIC}}= \argmax_k \left\lbrace \sup_{P}\log\mathbb{P}_P( \A\mid \hz(k))  - \left(\lambda n \log k + \frac{k(k+1)} 2 \log n \right) \right\rbrace.
\]
Now PML and our kBIC are both based on the likelihood, which is the marginal distribution of the adjacency matrix. \cite{wang2017likelihood} propose to approximate that quantity by the maximum complete likelihood where a community assignment estimator $\hz(k)$ has been plugged-in, namely 
\[
\hat k_{\textsc{PML}}= \argmax_k \left\lbrace \sup_{\pi,P}\log\Pp( \A ,\hz(k)) - \lambda \frac{k(k+1)} 2 n \log n\right\rbrace.
\]

In order to provide a fair comparison for all those likelihood-based methods, we use the same approximation and only vary the penalty terms that are used. This means that we rely on 
\[
\kBICsc= \argmax_k \left\lbrace \sup_{\pi,P}\log\Pp( \A ,\hz(k)) - \pen{n,k} \right\rbrace
\]
where $\pen{n,k}$ is given in Theorem \ref{thm:main} taking $\epsilon=0.05$.
In all three cases (CBIC, PML and kBICsc), we rely on the same plug-in estimate $\hz(k)$ obtained by spectral clustering \citep{Lei_SC_2015}. For the PML and CBIC methods, the tuning parameter $\lambda$ is set to $1/2$.

Finally, we also propose to approximate the marginal likelihood through a  variational inference method \citep{daudin2008}, via an evidence lower bound (ELBO) denoted $\mathcal J_k$ 
of the variational distribution. Thus, we can compute another approximation of our estimator defined as  
\[
\kBICelbo= \argmax_k \left\lbrace \mathcal J_k  - \pen{n,k} \right\rbrace.
\]

We consider both balanced and unbalanced community structures with $k=3$ communities and $n=1000$ nodes. The balanced setting has  community proportions $\pi=(1/3,1/3,1/3)$, while for the unbalanced setting, we consider $\pi=(0.1,0.3,0.6)$, representing communities of substantially different sizes. For each simulation setting, we generate 50 independent network realizations and report the average estimated number of communities. To control the simulation parameters, we consider two different scenarios,
with a within-community (resp. between-community) connection probability equal to $\rho_n a$ (resp. $\rho_n b$). 
Although the proposed estimator is proven to be consistent without imposing an upper bound on the number of communities, that is, by considering $1 \leq k \leq n$, in practice, we restrict the search to $1 \leq k \leq \kma$. In our simulations, we set $\kma=6$. 

\begin{figure}[H]
     \centering
     \begin{subfigure}[b]{0.48\textwidth}
         \centering
         \includegraphics[scale=0.45]{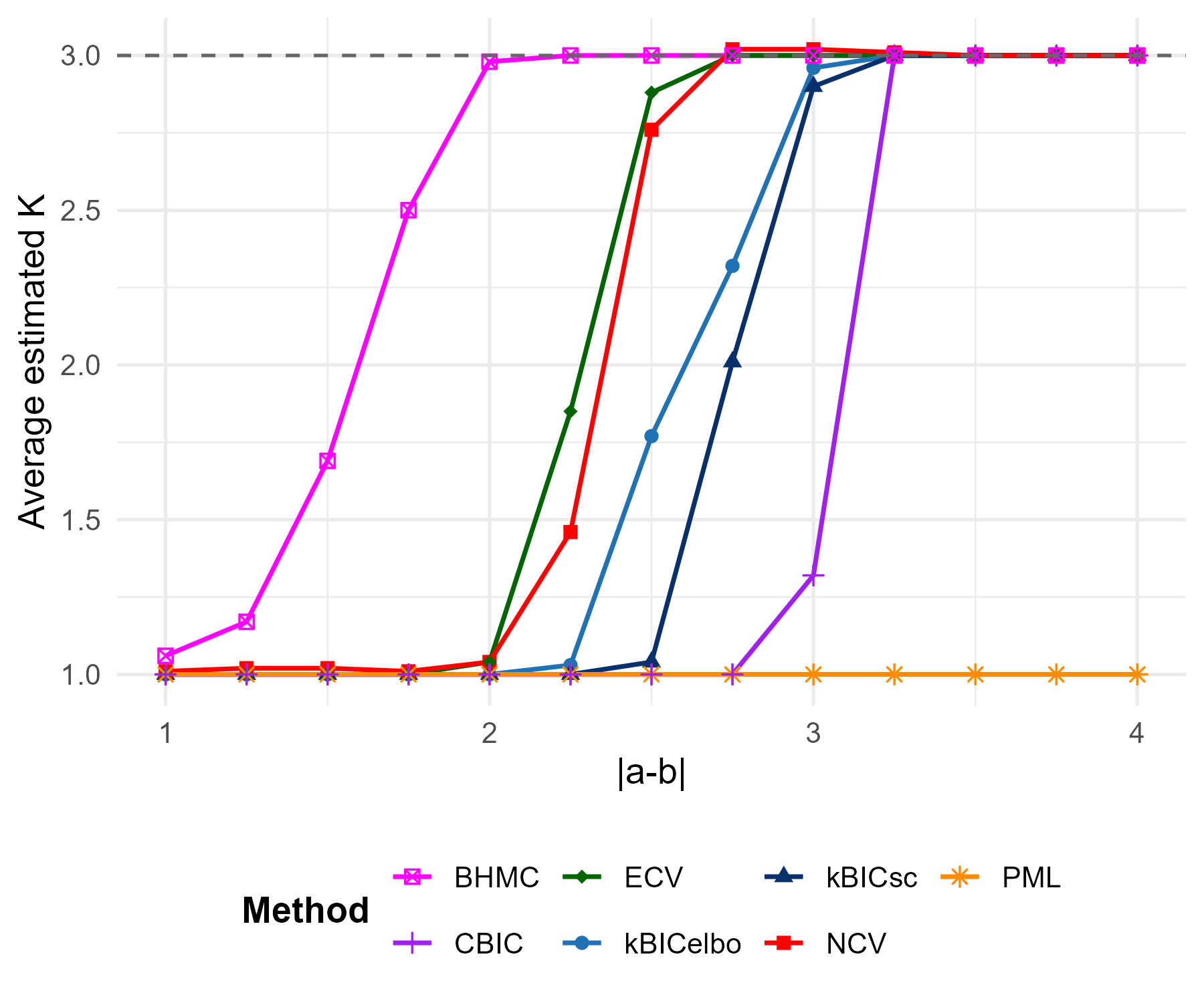}
         \caption{$\pi=(1/3,1/3,1/3)$.}
     \end{subfigure}\hfill
     \begin{subfigure}[b]{0.48\textwidth}
         \centering
         \includegraphics[scale=0.45]{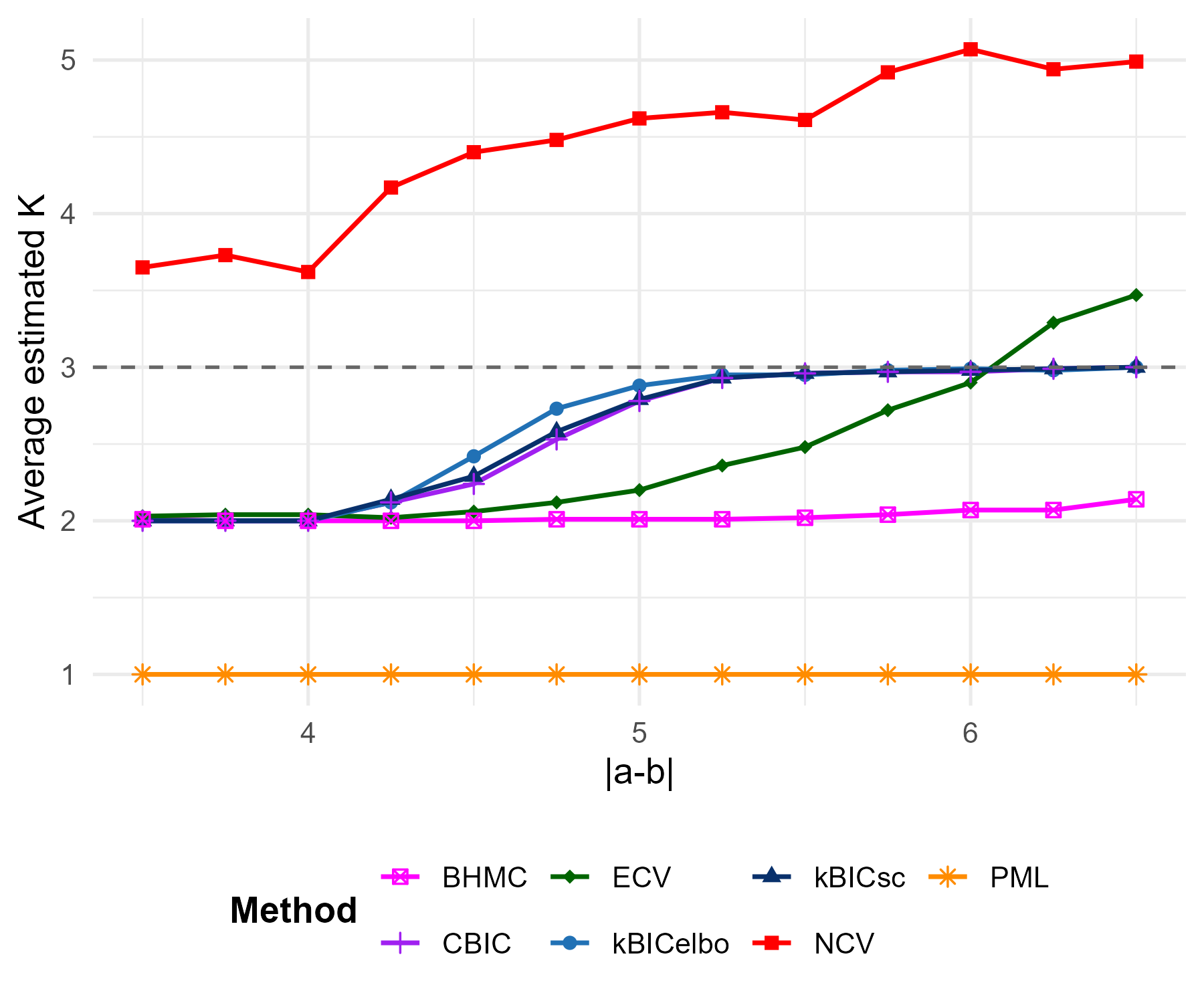}
         \caption{ $\pi=(0.1,0.3,0.6)$.}
     \end{subfigure}
     \caption{Average estimated number of communities versus $|a-b|$ for sparse network with $\rho_n=\log(n)/n$, $n=1000$, and $k=3$. Results are averaged over 50 independent network realizations.}
     \label{fig:error_logn}
\end{figure}

In the first scenario, we fix the sparsity parameter at $\rho_n=\log(n)/n$ (sparse setting) and evaluate the methods as the separation parameter $|a-b|$ varies. In Figure~\ref{fig:error_logn}, we observe that the proposed  kBICsc estimator outperforms the competing methods in the unbalanced setting. In particular, PML systematically underestimates the number of communities, frequently selecting $\hat{k}=1$. This behavior is likely due to its penalty term, $(\lambda k(k+1)n\log n)/2$, with $\lambda=1/2$, which grows rapidly with the number of communities and therefore strongly favors simpler models. 
In the less realistic balanced setting, the methods that are not likelihood-based perform better, but our estimator still outperforms the other likelihood-based methods (CBIC and PML).  Moreover, the variant of our estimator based on the likelihood approximation via ELBO (kBICelbo) performs better than the variant  based on the profile likelihood (kBICsc). This may be because the profile likelihood relies on a plug-in estimate of the community assignments and may therefore be affected by errors in community estimation.

\begin{figure}[H]
     \centering
     \begin{subfigure}[b]{0.48\textwidth}
         \centering
         \includegraphics[scale=0.45]{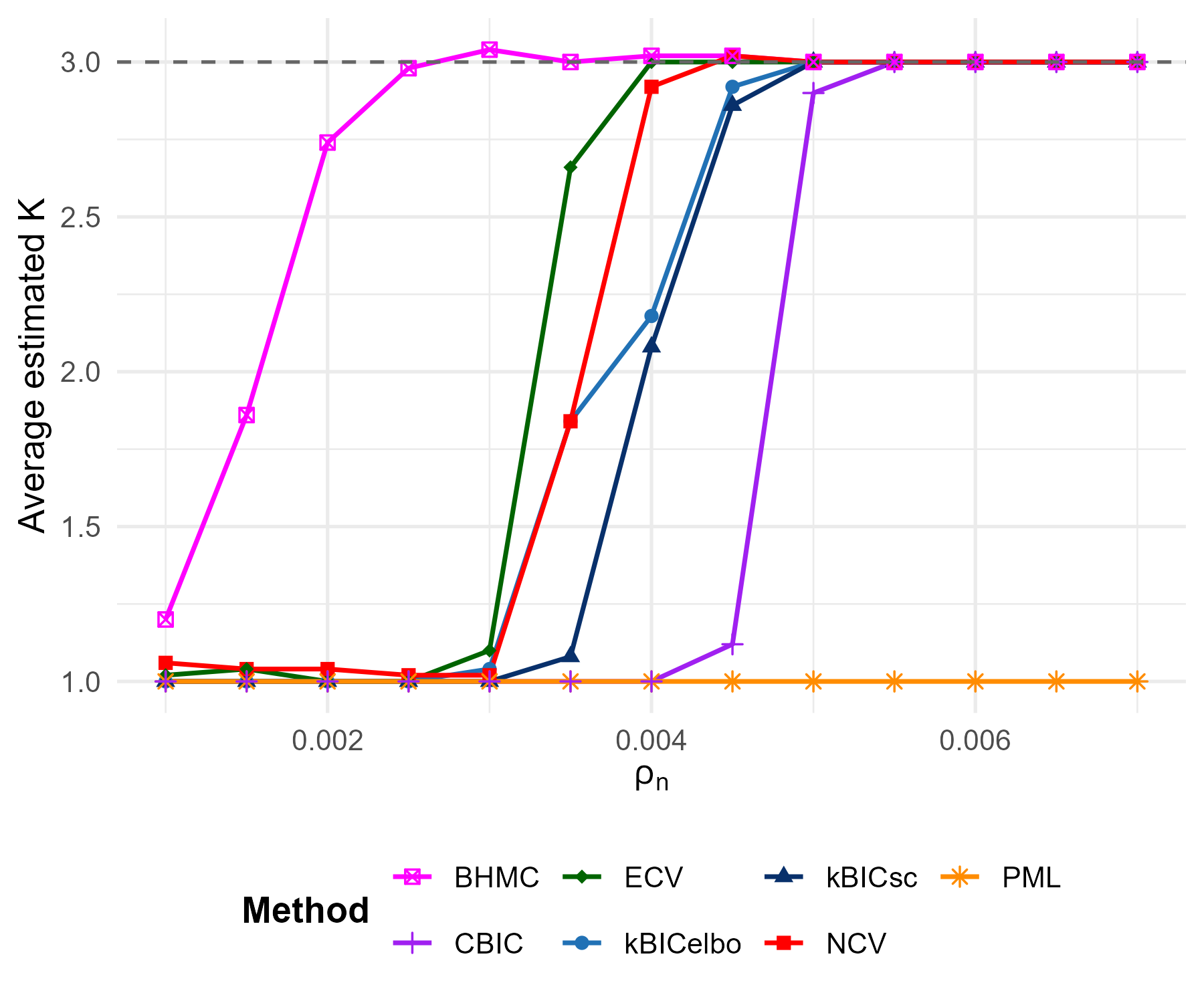}
         \caption{$\pi=(1/3,1/3,1/3)$.}
     \end{subfigure}\hfill
     \begin{subfigure}[b]{0.48\textwidth}
         \centering
         \includegraphics[scale=0.45]{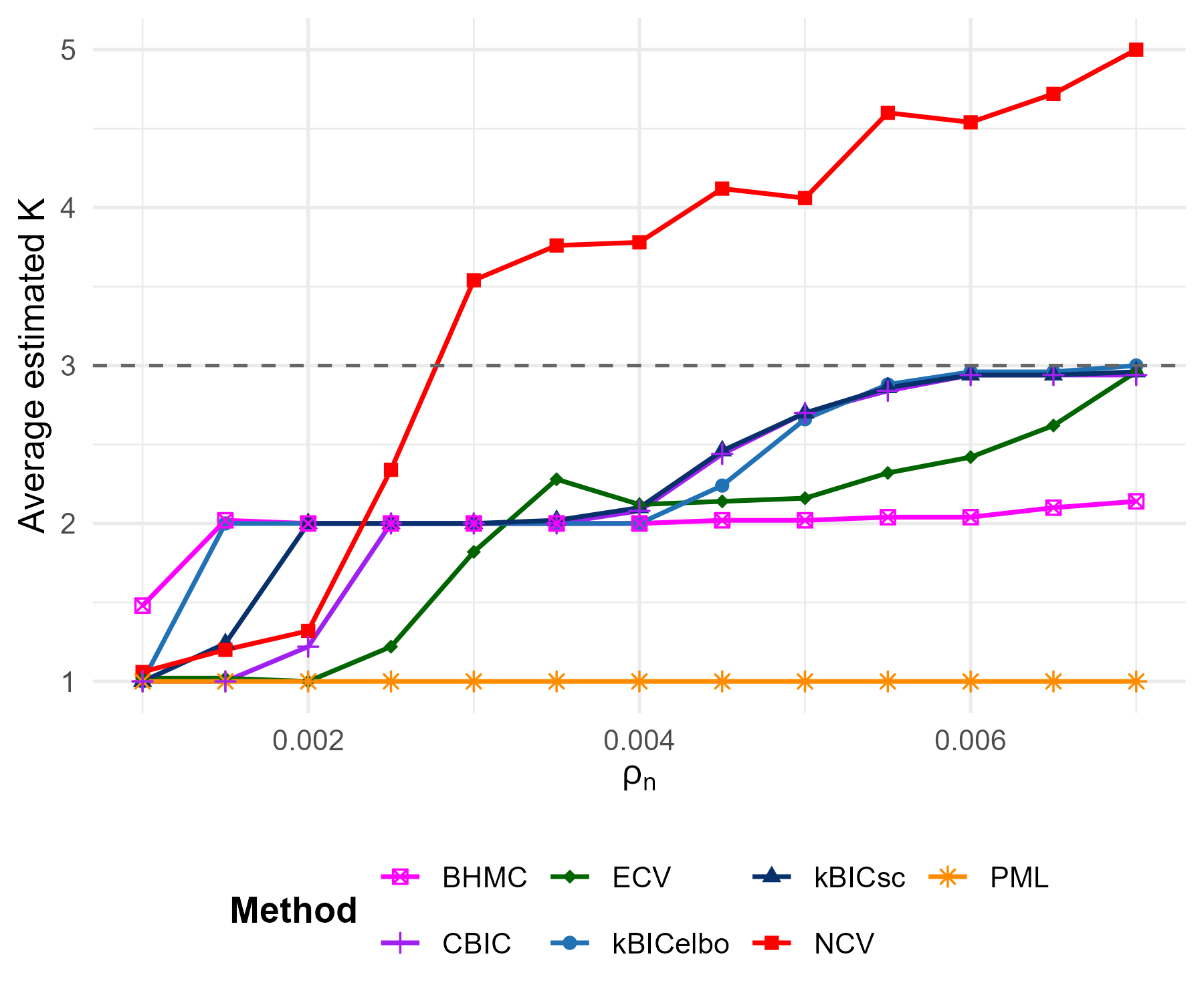}
         \caption{ $\pi=(0.1,0.3,0.6)$.}
     \end{subfigure}
     \caption{ Average estimated number of communities versus $\rho_n$ for networks with $n=1000$, $k=3$, $b=1$ and $a=5$ (balanced communities) or $a=7$ (unbalanced communities). Results are averaged over 50 independent network realizations.}
     \label{fig:error_rho}
\end{figure}

In the second scenario, we fix the between-community parameter at $b=1$ and consider $a=5$ for balanced communities and $a=7$ for unbalanced communities, while varying the sparsity parameter $\rho_n$ in the range $[\frac 1 n ; \frac 7 n]$ with stepsize $1/(2n)$. Figure~\ref{fig:error_rho} shows that, in the balanced setting, all methods except PML eventually recover the true number of communities as the network becomes denser. Among them, BHMC reaches the correct value for the smallest values of $\rho_n$, followed by ECV, NCV, kBICsc, and CBIC. Again, our kBICsc is the best among likelihood-based methods.  In contrast, the unbalanced setting is substantially more challenging. While kBICsc, CBIC, and ECV gradually approach the true value as $\rho_n$ increases, BHMC systematically underestimates the number of communities, remaining close to $\hat{k}=2$ throughout the range of $\rho_n$. Conversely, NCV exhibits a tendency to overestimate the number of communities, with the average estimate increasing well beyond the true value for denser networks. As in the previous experiment, PML consistently selects a single community, indicating that its penalty remains overly conservative in this setting. 
It is worth noting that kBICelbo slightly underperforms kBICsc in sparser networks with unbalanced communities, which might be partly related to the variational approximation.

\begin{figure}[H]
     \centering
     \begin{subfigure}[b]{0.48\textwidth}
         \centering
         \includegraphics[scale=0.45]{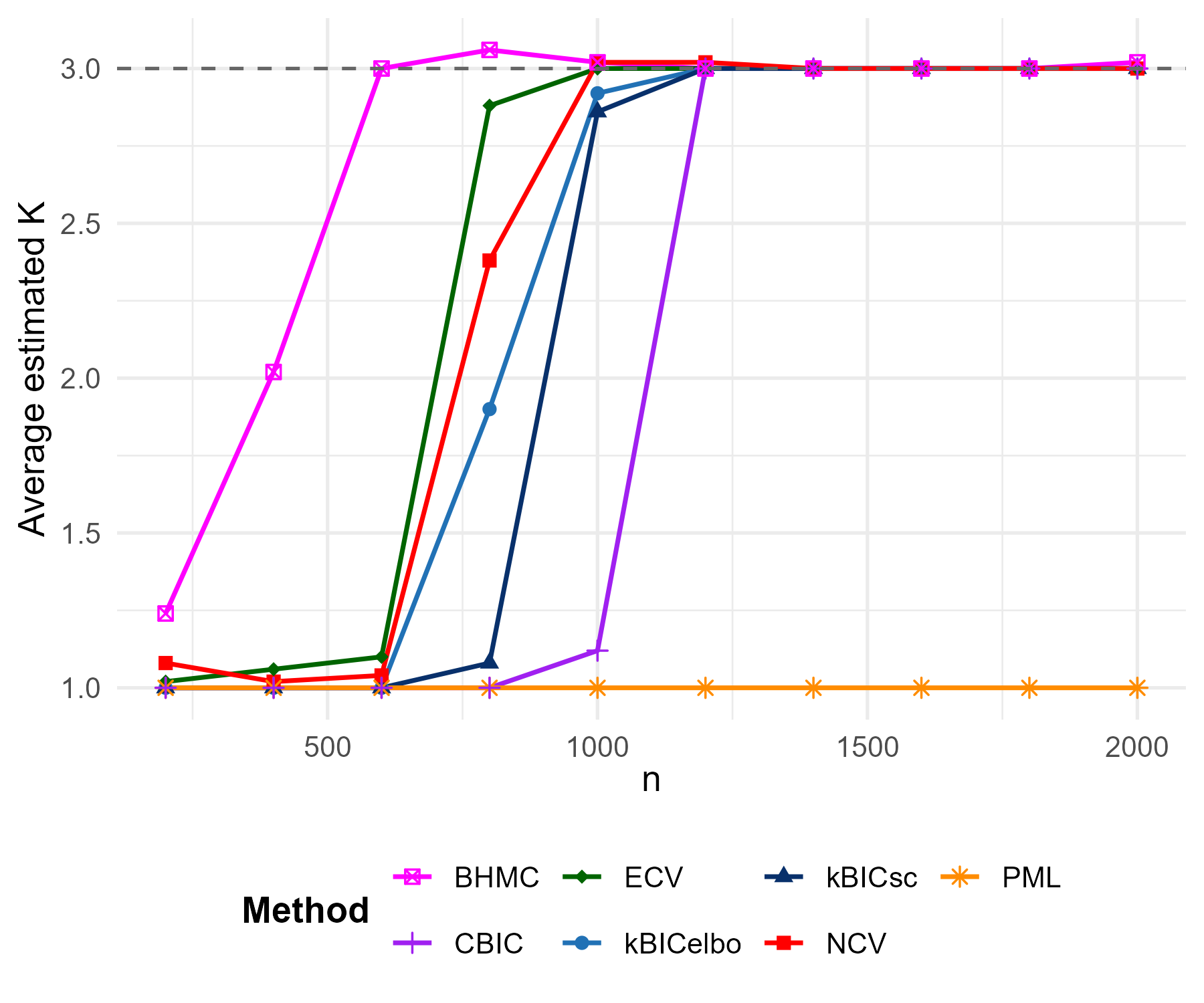}
         \caption{$\pi=(1/3,1/3,1/3)$.}
     \end{subfigure}\hfill
     \begin{subfigure}[b]{0.48\textwidth}
         \centering
         \includegraphics[scale=0.45]{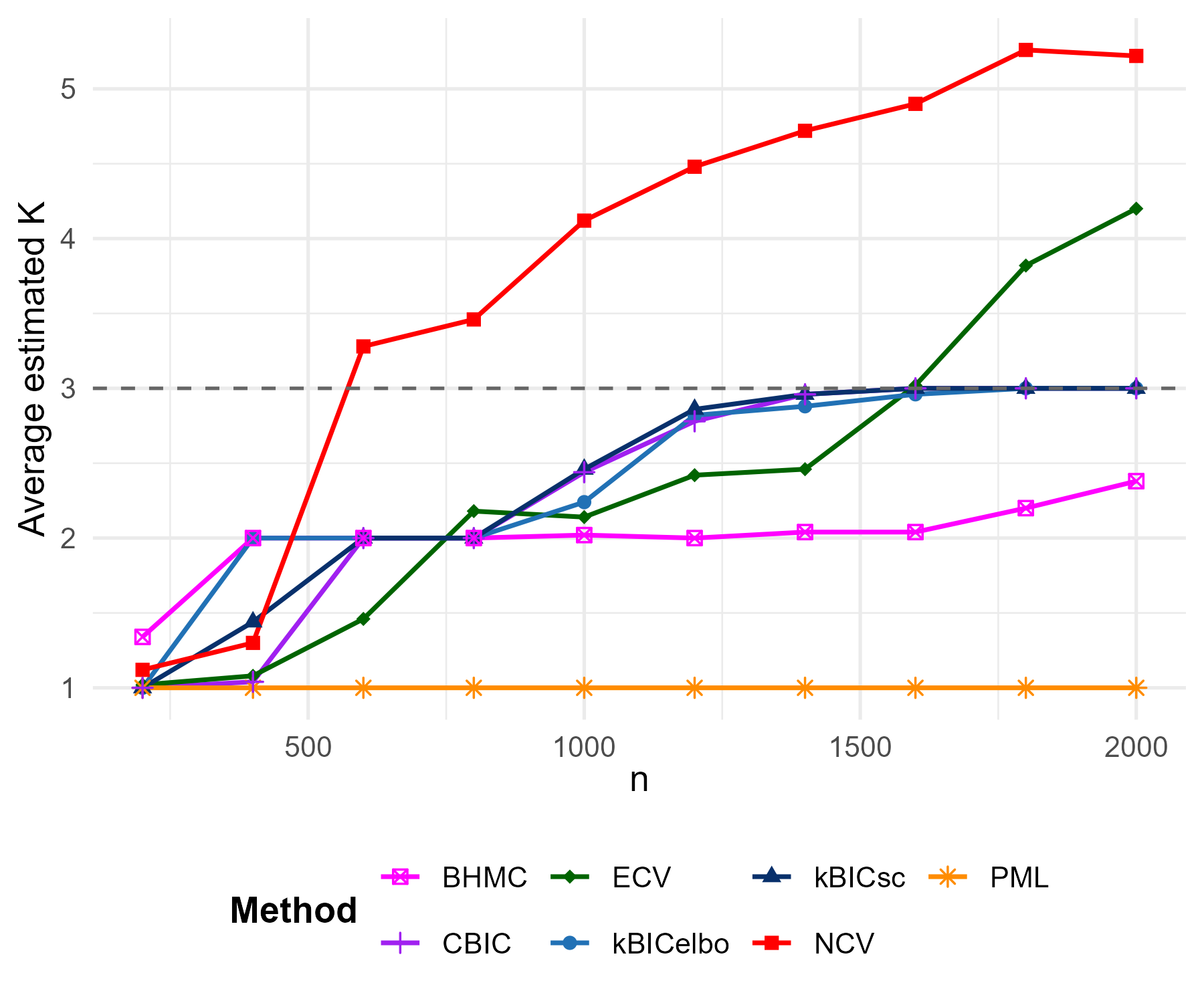}
         \caption{$\pi=(0.1,0.3,0.6)$.}
     \end{subfigure}
     \caption{Average estimated number of communities versus the network size $n$ with $\rho_n=0.0045$, $k=3$, $b=1$ and $a=5$ (balanced communities) or $a=7$ (unbalanced communities). Results are averaged over 50 independent network realizations.}
     \label{fig:error_n}
\end{figure}

To study the impact of the number of nodes $n$ on the performance of the estimators, we fix the between-community parameter at $b=1$ and consider $a=5$ for balanced communities and $a=7$ for unbalanced communities. Here we fix $\rho_n=0.0045$ and let $n\in \{ 200, 400, 600,\dots, 2000\}$. Figure~\ref{fig:error_n} shows that the kBICsc and kBICelbo estimators perform better than the likelihood-based estimators, CBIC and PML, for balanced networks.  In the unbalanced case, our kBICsc estimator is good for very small sample sizes and has similar performances to the best performers (BHMC for small to moderate $n$ and then CBIC as $n$ increases). Again, for the unbalanced setting, the kBICelbo underperforms KBICsc for moderate network sizes.  

\section{Discussion}\label{sec:discussion}

In this article we have shown that a sharp penalization in the  penalized maximum likelihood estimator \eqref{khat}, with penalty $\pen{k,n}=\sum_{i\leq k}(i(i+2)+\epsilon)\log n$, recovers the number of communities of a Stochastic Block Model eventually almost surely, without any a priori bound on the order and under the sole semi-sparse  assumption $n\rho_n\to\infty$.

This decreases considerably the penalty functions considered in the literature until now: the one used by the corrected BIC of \cite{Hu_etal_20}, whose estimator was based on profile likelihood, and has penalty $\frac{k(k+1)}{2}\log n+\lambda n\log k$, containing a term linear in $n$; and the even larger  penalty $\lambda\frac{k(k+1)}{2}\,n\log n$ of \cite{wang2017likelihood}.

In our approach, we used the method of types developed in Section~\ref{sec:overfitting} to control the
total mass of the models of order $k>k_0$ directly. As a result,  no term linear in $n$ is needed, and the penalty is of order $\log n$ for each fixed $k$. The weak sparsity assumption has a similar
origin: the underfitting part only requires the \emph{value} of the profile likelihood  to
concentrate uniformly over the label vectors, which holds as soon as $\rho_n n^2 \gg n$, and not the
maximizing label vector to be close to the true one, which would require $n\rho_n\geq\log n$ as in community detection and the works \cite{wang2017likelihood,Hu_etal_20}.

\appendix

\section{Non underestimation revisited}\label{sec:appendix}

In this section, we finish the proof of Theorem~\ref{theo:underfitting} by establishing~\eqref{main-ineq-under} when $k=k_0-1$. Doing this, we correct Lemmas~7 and 8  from \cite{CL20}, by proving them without using the convexity property of the limiting function of the normalized joint likelihood claimed in \citet[Lemma A.2]{wang2017likelihood}, which leads to the incorrect assertion that the maximizer of the function was a merging of the true communities. Remark~\ref{rem:not_convex} gives more details about this non convexity. 

By the definition of the joint maximum likelihood, given by \eqref{eq:maxlik}, we can write
\[
\frac{1}{\rho_n n^2}\log \sup_{(\pi,P)\in \Theta^{k}}\Pp(\Z=\e,\A) =  \frac{1}{\rho_n n^2} \Qk{k}{\e,\A} + \frac{1}{\rho_n n^2} H(\e)
\]
with 
\[
H(\e) = \sum_{1\leq a\leq k} \na{a}(\e) \log \frac{\na{a}(\e)}{n}.
\]
and 
\begin{equation}
\label{eq:profile_lik}
\Qk{k}{\e,\A} 
=  \sum_{1\leq a\leq b\leq k} \n{a}{b}(\e)\tau\left( \dfrac{\o{a}{b}(\e,\A)}{\n{a}{b}(\e)} \right),
\end{equation}
where $\tau(x)= x\log(x) + (1-x)\log(1-x)$.  
 In the semi-sparse regime, we will use a Taylor approximation for $\tau(x)$ when $x\to 0$ and substitute this function by $\gamma(x) = x\log x -x$.

Notice that  $\sup_{\e\in[k]^n} |H(\e)| \leq n\log k$. Thus proving that almost surely 
\begin{equation*}
\liminf_{n \rightarrow \infty}\dfrac{1}{\rho_n n^2 } \log\left(\frac{\sup_{(\pi,P)\in \Theta^{k_0}}\Pp(\Z,\A)}{\sup_{(\pi,P)\in \Theta^{k_0-1}}\Pp(\hz(k),\A)}\right) > 0
\end{equation*}
is equivalent to prove that almost surely 
\begin{equation*}
\liminf_{n \rightarrow \infty}\dfrac{1}{\rho_n n^2 } \biggl( \Qk{k_0}{\Z,\A}- \Qk{k_0-1}{\hz(k_0-1),\A}
\biggr) > 0.
\end{equation*}
This is established at the end of the section, in Lemma~\ref{lemma:ratio_underfitting1}, in the dense and semi-sparse regimes. 
The lemma is stated for an arbitrary label vector produced by the profile
likelihood, and this is where a uniform control over the $k^n$ possible label vectors is needed. \\

We now introduce some relevant definitions and a deterministic result that is the reason why underfitting is costly. The two results in the sequel are concentration statements to obtain the uniform upper bounds in Proposition~\ref{prop:unif_upper_dense} and~\ref{prop:unif_upper_sparse} (for the dense and sparse cases, respectively) to finally prove Lemma~\ref{lemma:ratio_underfitting1}. Establishing these will finally complete the proof of Theorem~\ref{theo:underfitting}.\\

Given $k\geq1$ and a label vector $\e\in[k]^n$, we define the confusion matrix $R(\e)\in \R_{\geq0}^{k\times k_0}$ relative to the true labels $\Z$ with entries
\[
[R(\e)]_{ra} =\frac1{n}\sum_{i=1}^n \1\{e_i=r,Z_i=a\}, \quad  r\in [k], a \in [k_0].
\]
The rows of $R(\e)$ sum to  $\na{r}(\e)/n$, for $r \in [k]$ and the columns sums are $\na{a}(\Z)/n$, for $a \in [k_0]$.

More generally, given a probability vector $q\in(0,1)^{k_0}$, we define
\[
\mathcal R_{k,k_0}(q)=\Bigl\{R\in \R_{\geq0}^{k\times k_0} :\ \textstyle\sum_{1\leq r\leq k}R_{ra}=q_a,   \forall a\in[k_0]\Bigr\}
\]
that is a compact convex subset of $\R^{k\times k_0}$ for any $q$ and $k\le k_0$. For $R\in\mathcal R_{k,k_0}(q)$ (that is not necessarily a confusion matrix), we write
$\nu_r(R)=\sum_{1\leq a\leq k_0} R_{ra}$ as the sum of the entries in the $r$-th row of $R$ and define
\begin{equation}\label{eq:def_mu}
\mu_{rs}(R)=\begin{cases}\nu_r(R)\nu_s(R), & r<s,\\[2pt] \nu_r(R)^2/2, & r=s.
\end{cases}
\end{equation}
For a symmetric $k_0\times k_0$ matrix $M$, we also define 
\begin{equation}\label{eq:def_u}
u_{rs}^M(R)=
\begin{cases}
\sum_{1\leq a,b\leq k_0}R_{ra}R_{sb}M_{ab}, & r<s,\\
\frac12\sum_{1\leq a,b\leq k_0}R_{ra}R_{sb}M_{ab}, & r=s.
\end{cases}
\end{equation}
Whenever $R=R(\e)$ is a confusion matrix, $\mu_{rs}(R(\e))$ is the number of pairs of nodes assigned in $\e$ to groups  $r$ and $s$, and if moreover $M$ is a connectivity matrix, $u_{rs}^M(R)$ corresponds to the (conditional) expected number of edges under a model with that connectivity and node assignment $\e$. 
In fact, observe that 
\begin{equation}\label{eq:nab_mu}
n_{rs}(\e)=
\begin{cases}
n^2\mu_{rs}(R(\e)), & r<s,\\
n^2\mu_{rr}(R(\e))-\dfrac{n}{2}\nu_r(R(\e)), & r=s , 
\end{cases}
\end{equation}
and for $1 \leq r < s\leq k$,  
\begin{equation}
\begin{split}
\E[\o{r}{s}(\e,\A)\mid\Z] &= \sum\limits_{1\leq i, j\leq n}\sum_{1\leq a,b\leq k_0} \1\{e_i=r,e_j=s,Z_i=a,Z_j=b\}P_{ab}\\
& = n^2\sum_{1\leq a,b\leq k_0} R_{ra}(\e)R_{sb}(\e)P_{ab}.
\end{split}
\end{equation}
For the case that $r=s$, we have
\begin{equation}
\begin{split}
&\E[\o{r}{s}(\e,\A)\mid\Z] = \frac{1}{2}\sum\limits_{i\neq j}\sum_{1\leq a,b\leq k_0} \1\{e_i=r,e_j=s,Z_i=a,Z_j=b\}P_{ab}\\
&\quad=\frac{1}{2}\sum\limits_{i, j}\sum_{1\leq a,b\leq k_0} \1\{e_i=r,e_j=s,Z_i=a,Z_j=b\}P_{ab} - \frac{1}{2}\sum_{i=1}^n \sum_{1\leq a\leq k_0}\1\{e_i=r,Z_i=a\}P_{aa}\\
& \quad = \frac{n^2}{2}\sum_{1\leq a,b\leq k_0} R_{ra}(\e)R_{sb}(\e)P_{ab} - \frac{n}{2}\sum_{1\leq a\leq k_0}R_{ra}(\e)P_{aa}.
\end{split}
\end{equation}
Thus, using $P=\rho_n S$, we get 
\begin{equation}\label{expected}
\E[\o{r}{s}(\e,\A)\mid\Z] = \begin{cases}
\rho_n n^2u_{rs}^S(R(\e)), & \text{ if } r < s    \\[3pt]
\rho_n n^2u_{rs}^S(R(\e)) - \dfrac{\rho_n n}{2}\sum_{1\leq a\leq k_0}R_{ra}(\e)S_{aa}& \text{ if } r =s.
\end{cases}
\end{equation}
Note that, whenever $\nu_r(R)\nu_s(R)>0$, the ratio $u_{rs}^M(R)/\mu_{rs}(R)$ can be written as a weighted average of the entries of $M$, namely 
\begin{equation}\label{eq:ratio_u_mu}
\frac{u_{rs}^M(R)}{\mu_{rs}(R)} = \sum_{1\leq a,b\leq k_0}w^{rs}_{ab}(R)M_{ab},
\end{equation}
where
\begin{equation}\label{eq:weights}
w^{rs}_{ab}(R) = \frac{R_{ra}R_{sb}}{\nu_r(R)\nu_s(R)} = \frac{R_{ra}}{\nu_r(R)}
\frac{R_{sb}}{\nu_s(R)}
\geq 0
\end{equation}
and
\begin{equation}
\sum_{1\leq a,b\leq k_0}w^{rs}_{ab}(R)=1.
\end{equation}
Indeed, $R_{ra}/\nu_r(R)$ represents the proportion of nodes assigned to group $r$ that belong to the true group $a$, and similarly $R_{sb}/\nu_s(R)$ represents the proportion of nodes assigned to group $s$ that belong to the true group $b$. Hence, $w^{rs}_{ab}(R)$ represents the relative contribution of pairs of nodes with true labels $(a,b)$ among all pairs assigned to groups $(r,s)$. Consequently, $u_{rs}^M(R)/\mu_{rs}(R)$ represents the average value of $M_{ab}$ over such pairs, with weights determined by the overlap between the candidate and true partitions.
In particular $u_{rs}^M(R)/\mu_{rs}(R)\in[0,M_{\max}]$, with 
\begin{equation*}
M_{\max}=\max_{1\le a,b\le k_0}\;M_{ab}.
\end{equation*}

In the next lemma, we define $\Phi_{g,M}$ as the limit of the normalized logarithm of the function $\Qk{k}{\e,\A}$, expressed in terms of the confusion matrix $R(\e)$ associated with  candidate community assignment $\e$. It shows that $\Phi_{g,M}$ is continuous and provides an upper bound that is attained when the true community structure is recovered. Moreover, when the number of candidate communities is smaller than the true number of communities, this upper bound cannot be attained, resulting in a strictly positive gap.

\begin{lemma}
\label{lem:jensen}
Let $M$ be a symmetric $k_0\times k_0$ matrix with entries in $[0, M_{\max}]$ 
and no two identical rows (or columns),  and let $g$ be a real, continuous and \emph{strictly convex} function on an interval containing
$[0,M_{\max}]$. Let $\pi \in(0,1)^{k_0}$ 
be a probability vector. For
$R\in\mathcal R_{k,k_0}(\pi)$ set
\begin{equation}
\label{eq:Phi_def}
\Phi_{g,M}(R)\;=\;\sum_{1\leq r\leq s\leq k}\mu_{rs}(R)g\left(\frac{u_{rs}^M(R)}{\mu_{rs}(R)}\right),
\end{equation}
where terms corresponding to $\mu_{rs}(R)=0$ are defined to be zero. Then,
\begin{enumerate}
\item[(i)] $\Phi_{g,M}(R)$ is continuous on $\mathcal R_{k,k_0}(\pi)$;
\item[(ii)] For every $k\geq1$ and every $R\in\mathcal R_{k,k_0}(\pi)$,
\[
\Phi_{g,M}(R)\leq \frac12\sum_{1\leq  a, b\leq k_0}\pi_a\pi_b\,g(M_{ab}),
\]
with equality for $k=k_0$ and $R=\Diag(\pi)$;
\item[(iii)] If $k<k_0$, then
\[
\Delta_g(k):= \frac12\sum_{1\leq a,b\leq k_0}\pi_a\pi_b\,g(M_{ab})\;-\;\sup_{R\in\mathcal R_{k,k_0}(\pi)}\Phi_{g,M}(R)\;>\;0 .
\]
\end{enumerate}
\end{lemma}

\begin{proof}

(i) Define 
\begin{equation}
    \varphi(u,\mu)=\begin{cases}
     \mu\,g(u/\mu),&   \mu>0, \\
      0 ,& (u,\mu)=(0,0), 
    \end{cases}
\end{equation}
and $\mathcal C=\{(u,\mu):\ \mu\geq0,\  0\leq u\leq \mu M_{\max}\}$.
Observe that by \eqref{eq:ratio_u_mu} and the fact that $\mu_{rs}(R)=0$ implies $u_{rs}^M(R)=0$, any $R \in \mathcal R_{k,k_0}(\pi)$ satisfies $(u_{rs}^M(R),\mu_{rs}(R))\in\mathcal C$ for every $1\leq r\leq s\leq k$.
First, consider the case $\mu_{rs}(R)>0$. 
By definitions \eqref{eq:def_mu} and \eqref{eq:def_u}, $\mu_{rs}(R)$ and $u_{rs}^M(R)$ are polynomial functions of $R$ and hence continuous wrt $R$. Since $\mu_{rs}(R)>0$, the ratio $u_{rs}^M(R)/\mu_{rs}(R)$ is continuous, and therefore, by the continuity of $g$, the function $R \mapsto \varphi(u_{rs}^M(R),\mu_{rs}(R))$ is continuous.
For the case $\mu_{rs}(R)=0$, notice that on $\mathcal{C}$,  we have 
\[
|\varphi(u,\mu)|\leq\mu\max\limits_{x\in[0, M_{\max}]}|g(x)|.
\]
Since $g$ is continuous on $[0,M_{\max}]$, the maximum on the right-hand side is finite, which implies that $\varphi$ is continuous at $(0,0)$. Thus, $\Phi_{g,M}(R)=\sum_{r\leq s}\varphi(u_{rs}^M(R),\mu_{rs}(R))$ is
continuous.

(ii) Fix $R\in\mathcal R_{k,k_0}(\pi)$ and a pair $r\leq s$ with $\mu_{rs}(R)>0$. By \eqref{eq:ratio_u_mu} and Jensen's inequality
applied to the convex function $g$ and the probability weights $(w^{rs}_{ab})_{a,b}$, we have
\begin{equation}\label{eq:jensen_step}
g\!\left(\frac{u_{rs}^M(R)}{\mu_{rs}(R)}\right)=g\biggl(\;\sum_{1\leq a,b\leq k_0}w^{rs}_{ab}(R)M_{ab}\biggr)
\;\leq\;\sum_{1\leq a,b\leq k_0}w^{rs}_{ab}(R)\,g(M_{ab}) .
\end{equation}
Multiplying by $\mu_{rs}$ and summing over $r\leq s$, and using
$\mu_{rs}w^{rs}_{ab}=R_{ra}R_{sb}$ for $r<s$ and $\mu_{rr}w^{rr}_{ab}=\frac12R_{ra}R_{rb}$, we
obtain
\begin{equation*}
\begin{split}
\Phi_{g,M}(R)\;&\leq\;\sum_{1\leq a,b\leq k_0}g(M_{ab})\Bigl[\sum_{1\leq r<s \leq k}R_{ra}R_{sb}+\frac12\sum_{1\leq r \leq k}R_{ra}R_{rb}\Bigr]\\
&=\sum_{1\leq a< b\leq k_0}g(M_{ab})\Bigl[\sum_{1\leq r< s \leq k}R_{ra}R_{sb} + R_{rb}R_{sa} +\sum_{1\leq r \leq k}R_{ra}R_{rb}\Bigr]\\
&\quad+ \sum_{1\leq a\leq k_0}g(M_{aa})\Bigl[\sum_{1\leq r<s \leq k}R_{ra}R_{sa}+\frac12\sum_{1\leq r \leq k}R^2_{ra}\Bigr], 
\end{split}
\end{equation*}
where the last equality uses that $M$ is symmetric.
Moreover
\begin{align*}
\sum_{1\leq r< s \leq k}R_{ra}R_{sb} + R_{rb}R_{sa} +\sum_{1\leq r \leq k}R_{ra}R_{rb}
&=\sum_{1\leq r,s\leq k}R_{ra}R_{sb}=\pi_a\pi_b,
\end{align*}
\begin{equation}
\sum_{1\leq r<s \leq k}R_{ra}R_{sa}+\frac12\sum_{1\leq r \leq k}R^2_{ra}= \frac{1}{2}\sum_{1\leq r,s \leq k}R_{ra}R_{sa} = \frac{1}{2}\pi_a^2
\end{equation}
then the stated inequality follows. 

If $k=k_0$ and $R=\Diag(\pi)$ then $\nu_a=\pi_a$, $u_{ab}/\mu_{ab}=M_{ab}$ and
\[\Phi_{g,M}(R)= \frac12 \sum_{1\leq a,b\leq k_0}\pi_a\pi_b\,g(M_{ab}), 
\] 
so equality holds.

(iii) Let $k<k_0$ and suppose that equality holds in (ii) for some $R\in\mathcal R_{k,k_0}(\pi)$. Then
\eqref{eq:jensen_step} must be an equality for every pair $r\leq s$ with $\mu_{rs}>0$. Since $g$ is \emph{strictly} convex, this forces $M_{ab}$ to be constant on the support
$\mathcal S_{rs}=\{(a,b)\in [k_0]^2 : R_{ra}R_{sb}>0\}$ of the weights $w^{rs}$. Every column $a$ of $R$ has
$\sum_rR_{ra}=\pi_a>0$, so that there exists some $r$ such that $R_{ra}>0$. 
As $R$ has $k_0$ columns and only $k<k_0$ rows, then there must exist a pair $a\neq a'$ in $[k_0]$ and $r\in[k]$ with $R_{ra}>0$ and
$R_{ra'}>0$. 

Let now $b\in[k_0]$ be arbitrary and choose $s$ with $R_{sb}>0$. Then, $\nu_r(R)\geq R_{ra}>0$ and $\nu_s\geq R_{sb}>0$, so $\mu_{rs}>0$, and both $(a,b)$ and $(a',b)$
belong to $\mathcal S_{rs}$ if $r\leq s$, while both $(b,a)$ and $(b,a')$ belong to
$\mathcal S_{sr}$ if $s<r$. 
In either case we conclude $M_{ab}=M_{a'b}$. As $b$ was arbitrary,
the rows $a$ and $a'$ of $M$ coincide, contradicting the hypothesis. Therefore the inequality in
(ii) is strict at every $R\in\mathcal R_{k,k_0}(\pi)$, and by (i) and compactness the maximum of
$\Phi_{g,M}$ is attained and is strictly smaller than $\frac12\sum_{1\leq a,b\leq k_0}\pi_a\pi_b\,g(M_{ab})$.
\end{proof}

We turn to the two concentration statements. Both are uniform over the $k^n$ label vectors, which
is affordable precisely because $\rho_n n^2 \gg n$ under the assumption $n\rho_n\to\infty$.
This generalises the concentration results in \citet{Lucie} that assumed $\rho_nn\geq C\log n$ for a sufficiently large constant $C$.

\begin{lemma}
\label{lem:bernstein}
Let $(\Z,\A)$ be a SBM of order $k_0$ with parameters $(\pi,\rho_nS)$, with $\rho_n n\to\infty$, and fix
$k\geq1$. Then, almost surely,
\[
\lim_{n\to\infty}\ \max_{\e\in[k]^n}\ \max_{1\leq a\leq b\leq k}\
\frac{1}{\rho_n n^2}\Bigl|\o{a}{b}(\e,\A)-\E\bigl[\o{a}{b}(\e,\A)\mid\Z\bigr]\Bigr| \;=\;0 .
\]
\end{lemma}

\begin{proof}
Fix $\delta>0$ and work conditionally on $\Z$. For $\e\in[k]^n$ and a pair
$a\leq b$, the counter $\o{a}{b}(\e,\A)$ is a sum of at most $\binom n2$ variables
$A_{ij}$, $i<j$, which are conditionally independent Bernoulli variables with parameters
$\rho_nS_{Z_iZ_j}\leq\rho_n\sma$. 
Hence
$D_{ab}(\e,\A)=\o{a}{b}(\e,\A)-\E[\o{a}{b}(\e,\A)\mid\Z]$ is a sum of centered independent variables
bounded by $1$ in absolute value, with conditional variance at most
$v_n=\tfrac12 \rho_n n^2\sma$. Bernstein's inequality \citep[Theorem~2.10]{Boucheron} gives, with
$t=\delta \rho_n n^2$,
\[
\Pp\bigl(|D_{ab}(\e,\A)|>t\mid \Z\bigr)\;\leq\;2\exp\Bigl(-\frac{t^2/2}{v_n+t/3}\Bigr)
\;=\;2\exp\bigl(-c_\delta\, \rho_n n^2\bigr),
\]
where $c_\delta=\dfrac{\delta^2/2}{\sma/2+\delta/3}>0$. 
Since the  bound does not depend on $\e$ neither on the pair $(a,b)$, nor on $\Z$, a union bound over the
$k^n$ label vectors and the $k(k+1)/2$ pairs $(a,b)$ yields
\begin{equation*}
\begin{split}
\Pp\Bigl(\max_{\e\in [k]^n}\max_{1\leq a\leq b\leq k}|D_{ab}(\e,\A)|>\delta \rho_n n^2\Bigr)
 &\leq\;2k^{n+2}\exp\bigl(-c_\delta \rho_n n^2\bigr)\\
&= 2\exp\bigl(-c_\delta \rho_n n^2+(n+2)\log k\bigr).
\end{split}
\end{equation*}
Since $n\rho_n\to\infty$ we have $c_\delta \rho_n n^2\geq 2(n+2)\log k+n$ for
all $n$ large enough, so the right-hand side is bounded by $2e^{-n}$ for $n$ large, and is
therefore summable. The Borel-Cantelli lemma gives
$\max_{\e\in[k]^n}\max_{1\leq a\leq b\leq k}|D_{ab}(\e,\A)|\leq\delta \rho_n n^2$ eventually almost surely. As $\delta>0$ is arbitrary, the result follows. 
\end{proof}

\begin{lemma}
\label{lem:chernoff}
Under the assumptions of Lemma~\ref{lem:bernstein}, almost surely for all $n$ large enough,
\[
\max_{\e\in[k]^n}\ \max_{1\leq a\leq b\leq k}\
\o{a}{b}(\e,\A)\,\log\!\left(\frac{\o{a}{b}(\e,\A)}{e\,\sma\,\rho_n\,\n{a}{b}(\e)}\right)
\;\leq\;3n\log(k+1),
\]
with the convention that the left-hand side is $0$ when $\o{a}{b}=0$.
\end{lemma}

\begin{proof}
We  first observe that, conditionally on $\Z$ and for a fixed 
$\e$, the variable $\o{a}{b}(\e,\A)$ is a sum of independent Bernoulli random variables with $\E[\o{a}{b}(\e,\A)\mid\Z]\leq \mu$, where $\mu:=\sma\rho_n\n{a}{b}(\e)>0$, as in the contrary case we have $\o{a}{b}=0$ and the inequality is trivial. We consider here only the case $1\leq a<b\leq k$ (the case $a=b$ can be handled similarly). Then, for every $\lambda\geq 0$ and by
the inequality $1+x\leq e^x$, valid for all $x\in\R$, we have that 
\[
\E(e^{\lambda \o{a}{b}(\e,\A)}\mid\Z)=\prod_{\substack{i\neq j\\e_i=a,e_j=b}} \bigl(1+ P_{Z_iZ_j}(e^\lambda-1)\bigr)\;\leq\;\exp\bigl(\mu(e^\lambda-1)\bigr).
\]
Let $t\geq \mu>0$. Markov's inequality applied to
$e^{\lambda \o{a}{b}(\e,\A)}$ given $\Z$ gives, for every $\lambda\geq0$
\begin{equation*}
\begin{split}
\Pp(\o{a}{b}(\e,\A)\geq t \mid \Z)\;&\leq\;e^{-\lambda t}\,\E(\,e^{\lambda \o{a}{b}(\e,\A)}\mid\Z)\\
&\leq\;\exp\bigl(-\lambda t+\mu(e^\lambda-1)\bigr).
\end{split}
\end{equation*}
The exponent is minimized at $\lambda=\log(t/\mu)$, which is admissible ($\lambda\geq0$)
precisely because $t\geq\mu$. 
With this choice of $\lambda$ we further obtain that 
\begin{equation}
\label{eq:chernoff_poisson}
\Pp(\o{a}{b}(\e,\A)\geq t \mid \Z)\;\leq\;\exp\Bigl(-t\log\frac t\mu+t-\mu\Bigr)
\;\leq\;e^{-\psi(t)},
\end{equation}
with $\psi(t):=t\log\frac{t}{e\mu}$. 
The function $\psi$ is continuous on $[0,\infty)$, with $\psi(0)=0$, and $\psi'(t)=\log(t/\mu)$. Hence $\psi$ decreases on $[0,\mu]$, increases on $[\mu,\infty)$, is non positive on $[0,e\mu]$, vanishes at
$e\mu$ and tends to $+\infty$. Consequently, for every $s>0$ there is a unique $t_s>e\mu$
such that $\psi(t_s)=s$, and $\{\psi(\o{a}{b}(\e,\A))\geq s\}=\{\o{a}{b}(\e,\A)\geq t_s\}$. Since $t_s\geq\mu$,
\eqref{eq:chernoff_poisson} applies and yields, for all $s>0$ that 
\begin{equation}
\label{eq:psi_tail}
\Pp\bigl(\psi(\o{a}{b}(\e,\A))\geq s \mid\Z\bigr)\;=\;\Pp(\o{a}{b}(\e,\A)\geq t_s\mid\Z)\;\leq\;e^{-\psi(t_s)}\;=\;e^{-s}.
\end{equation}
Taking $s=3n\log(k+1)$ and a union bound over the $k^n$ label vectors
and the $k(k+1)/2$ pairs,
\begin{equation*}
\begin{split}
\Pp\Bigl(\max_{\e\in[k]^n}\max_{1\leq a\leq b\leq k}\psi\bigl(\o{a}{b}(\e,\A)\bigr)>3n\log(k+1)\Bigr)
&\leq\;(k+1)^{n+2}(k+1)^{-3n}\\
&=\;(k+1)^{-2n+2},
\end{split}
\end{equation*}
which is summable in $n$. The conclusion follows from the Borel-Cantelli lemma.
\end{proof}

We can now state the uniform upper bounds (separately for the dense and the semi-sparse cases) that replace the coupling step in \citet{CL20}. Recall that
\[
E_n=\sum_{1\leq a\leq b\leq k}\o{a}{b}(\e,\A)
\]
is the total number of edges of the graph and
\emph{does not depend on} $\e$. The bound will be given by the function $\Phi_{g,M}$ defined by \eqref{eq:Phi_def},
with $g(x)=\tau(x)=x\log x+(1-x)\log(1-x)$ and $M=P$
in the dense regime, or  $g(x)=\gamma(x)= x\log x-x$ and $M=S$ in the semi-sparse regime.

\begin{proposition}[Dense case]\label{prop:unif_upper_dense}
Fix $1\le k\le k_0$ and let $(\Z,\A)$ be a SBM of order $k_0$. If $\rho_n=1$ 
and $P$ has no two equal rows, then almost surely
\[
\limsup_{n\to\infty}\ \max_{\e\in[k]^n}\;
\frac{1}{n^2}\Qk{k}{\e,\A}\;\leq\;\sup_{R\in\mathcal R_{k,k_0}(\pi)}\Phi_{\tau,S}(R).
\]
Moreover, at $k=k_0$ and $\e=\Z$, we have the almost sure convergence 
\[
\frac{1}{n^2}\Qk{k_0}{\Z,\A} \mathop{\longrightarrow}_{n\to +\infty}
\Phi_{\tau,S}(\Diag(\pi))= \frac12\sum_{1\leq a, b\leq k_0}\pi_a\pi_b\tau(S_{ab}).
\]
\end{proposition}

\begin{proof}
By Lemma~\ref{lem:bernstein}, for any $\delta\in(0,1)$, almost surely, for all sufficiently large $n$,
all $\e\in[k]^n$, and all $1\leq a\leq b\leq k$,
\begin{equation}\label{eq:unif_dev}
\bigl|\o{a}{b}(\e,\A)-\E[\o{a}{b}(\e,\A)\mid\Z]\bigr|\leq\delta  n^2.
\end{equation}
From \eqref{expected} we have, for every $\e\in[k]^n$, that 
\begin{equation}\label{eq:cond_mean}
\begin{split}
\left| \E[\o{a}{b}(\e,\A)\mid\Z]- \,n^2\,u_{ab}^S\bigl(R(\e)\bigr)\right|&\leq \dfrac{ n}{2}\sum_{1\leq a'\leq k_0}R_{aa'}(\e)S_{a'a'}\\
& \leq \dfrac{ n }{2}
\end{split}
\end{equation}
using the fact that the row sums of $R(\e)$ are bounded by one.
In the same way, by Equation \eqref{eq:nab_mu}
\begin{equation}\label{eq:bound_nab_mu}
\begin{split}
\bigl|\n{a}{b}(\e)-n^2\mu_{ab}(R(\e))\bigr|\leq \dfrac{n}{2}\nu_a(R(\e))\leq \frac{n}{2}.
\end{split}
\end{equation}

For ease of notation write $\n{a}{b}=\n{a}{b}(\e)$, $\o{a}{b}=\o{a}{b}(\e,\A)$ and $R=R(\e)$.
For $\rho_n=1$ and $P=S$, we want to bound
\begin{equation}
\left| \frac{1}{n^2}\Qk{k}{\e,\A}-\Phi_{\tau,S}(R)\right| \leq \sum_{1\leq a\leq b\leq k} \left| \frac{\n{a}{b}}{n^2}\tau\left(\frac{\o{a}{b}}{\n{a}{b}} \right) - \mu_{ab}(R)\tau\left(\frac{u_{ab}^S(R)}{\mu_{ab}(R)}\right)\right|.
\end{equation}
By adding and subtracting $ \frac{\n{a}{b}}{n^2}\tau\left(\frac{u_{ab}^S(R)}{\mu_{ab}(R)}\right)$ and applying the triangular inequality, we obtain
\begin{equation}
\begin{split}
 \left| \frac{\n{a}{b}}{n^2}\tau\left(\frac{\o{a}{b}}{\n{a}{b}} \right) - \mu_{ab}(R)\tau\left(\frac{u_{ab}^S(R)}{\mu_{ab}(R)}\right)\right| &\leq\frac{\n{a}{b}}{n^2} \left| \tau\left(\frac{\o{a}{b}}{\n{a}{b}} \right) -\tau\left(\frac{u_{ab}^S(R)}{\mu_{ab}(R)}\right)\right| \\
 &\quad+ \left|\tau\left(\frac{u_{ab}^S(R)}{\mu_{ab}(R)}\right)\right|\left| \frac{\n{a}{b}}{n^2} - \mu_{ab}(R)\right|\\
 &  \leq\frac{\n{a}{b}}{n^2} \left| \tau\left(\frac{\o{a}{b}}{\n{a}{b}} \right) -\tau\left(\frac{u_{ab}^S(R)}{\mu_{ab}(R)}\right)\right| + \frac{\log 2}{2n} ,
\end{split}
\end{equation}
where the last inequality follows from the fact that $|\tau(x)|\leq\log2$ on $[0,1]$ and by \eqref{eq:bound_nab_mu}.
By Lemma  6 in \cite{vdp_vdv}, the function $\tau: [0,1]\to \mathbb R$ satisfies $|\tau(x) - \tau(y)| \leq l(|x-y|)$, for $l(x)=2x[1\vee \log(1/x)]$. This implies that $|v\tau(x/v)-v\tau(y/v)|\leq l(|x-y|)$, uniformly in $v \in [0,1]$.
Using this result, we have that
\begin{equation}
\frac{\n{a}{b}}{n^2} \left| \tau\left(\frac{\o{a}{b}}{\n{a}{b}} \right) -\tau\left(\frac{u_{ab}^S(R)}{\mu_{ab}(R)}\right)\right| \leq l\left( \left| \frac{\o{a}{b}}{n^2} - \frac{\n{a}{b}}{n^2}\frac{u_{ab}^S(R)}{\mu_{ab}(R)} \right|\right).
\end{equation}
By adding and subtracting the terms $\E(\o{a}{b}\mid \Z)/n^2$ and $u_{ab}^S(R)$ we obtain
\begin{equation}
\begin{split}
\left| \frac{\o{a}{b}}{n^2} - \frac{\n{a}{b}}{n^2}\frac{u_{ab}^S(R)}{\mu_{ab}(R)} \right| 
\leq &\left| \frac{\o{a}{b}}{n^2} - \frac{\E(\o{a}{b}\mid \Z)}{n^2}  \right| + \left| \frac{\E(\o{a}{b}\mid \Z)}{n^2} - u_{ab}^S(R) \right| \\
&\qquad+ \frac{u_{ab}^S(R)}{\mu_{ab}(R)}\left|\mu_{ab}(R) - \frac{\n{a}{b}}{n^2}  \right|\\
 \leq & \delta + \frac{1}{n}.
 \label{eq:bound_o_ratio_dense}
\end{split}
\end{equation}
The last inequality follows from \eqref{eq:unif_dev}, \eqref{eq:cond_mean}, and \eqref{eq:bound_nab_mu} 
together with the bound
\begin{equation}
\frac{u_{ab}^S(R)}{\mu_{ab}(R)}
\leq \sum_{1\leq a',b'\leq k_0}w^{ab}_{a'b'}(R)
= 1,
\end{equation}
which follows from \eqref{eq:ratio_u_mu}. Thus, using the fact that the function $l(\cdot)$ is increasing, we conclude that
\begin{equation}\label{eq:bound_fork0}
\left| \frac{1}{n^2}\Qk{k}{\e,\A}-\Phi_{\tau,S}(R)\right| \leq \frac{k(k+1)}{2}\left( l\Big( \delta + \frac{1}{n} \Big) + \frac{\log 2}{2n}\right)
\end{equation}
for all $n$ large enough and all $\e\in[k]^n$, so that 
\begin{equation}
 \frac{1}{n^2}\Qk{k}{\e,\A} \leq \Phi_{\tau,S}(R) + \frac{k(k+1)}{2}\left( l\Big( \delta + \frac{1}{n} \Big) + \frac{\log 2}{2n}\right).
\end{equation}

The matrix $R(\e)$ belongs to $\mathcal R_{k,k_0}(q_n)$, $q_n=(\na{a}(\Z)/n)_{a=1,\dots,k_0}$, with 
$\na{a}(\Z)/n\to\pi_a$, $a=1,\dots,k_0$, almost surely by the strong law of large numbers. Since $\Phi_{\tau,S}$ is continuous on
the compact set of all nonnegative $k\times k_0$ matrices of total mass at most one, we get
\begin{equation}\label{eq:lim_sup_phi}
    \limsup_{n\to\infty}\ \sup_{R\in\mathcal R_{k,k_0}(q_n)}\Phi_{\tau,S}(R)\;\leq\;\sup_{R\in\mathcal R_{k,k_0}(\pi)}\Phi_{\tau,S}(R), 
\end{equation}
Combining this with the previous bound, we obtain
\begin{equation}
\begin{split}
\limsup_{n\to\infty}\max_{\e\in[k]^n} \frac{1}{n^2}\Qk{k}{\e,\A}
\leq \sup_{R\in\mathcal R_{k,k_0}(\pi)} \Phi_{\tau,S}(R)
+\frac{k(k+1)}{2}l(\delta),
\end{split}
\end{equation}
almost surely. Since $\delta>0$ is arbitrary, $l(\delta)\to0$ as $\delta\downarrow0$ and $k \le  k_0$ the result follows. 
Finally, for $k=k_0$ and $\e=\Z$, we have $R(\Z)=\Diag(q_n)\to\Diag(\pi)$ almost surely. Going back to~\eqref{eq:bound_fork0} and using the continuity of $\Phi_{\tau,S}$ and same convergence arguments concludes the proof.
\end{proof}

\begin{proposition}[Semi-sparse case]\label{prop:unif_upper_sparse}
Fix $1\le k\le k_0$ and let $(\Z,\A)$ be a SBM of order $k_0$. If $\rho_n\to0$ and $n\rho_n\to\infty$ and $S$ has all  entries in $[0,\sma]$ and no two equal rows,  then almost surely
\[\limsup_{n\to\infty}\ \max_{\e\in[k]^n} \frac{1}{\rho_n n^2}\biggl(\Qk{k}{\e,\A}-E_n\log\rho_n\biggr)
\leq\sup_{R\in\mathcal R_{k,k_0}(\pi)}\Phi_{\gamma,S}(R).\]
Moreover, at $k=k_0$ and $\e=\Z$, we have the almost sure convergence 
\[
\frac{1}{\rho_n n^2}\biggl(\Qk{k_0}{\Z,\A}-E_n\log\rho_n\biggr)
\mathop{\longrightarrow}_{n\to +\infty}
\Phi_{\gamma,S}(\Diag(\pi))= \frac12\sum_{1\leq a, b\leq k_0}\pi_a\pi_b\gamma(S_{ab}) . 
\]
\end{proposition}

\begin{proof}
We consider the semi-sparse case with $\rho_n\to 0$ with  $n\rho_n\to \infty$ as $n\to \infty$. The proof follows the same lines as the one of Proposition~\ref{prop:unif_upper_dense}. 
For ease of notation, write $\n{a}{b}=\n{a}{b}(\e)$, $\o{a}{b}=\o{a}{b}(\e,\A)$ and $R=R(\e)$. Let us recall that 
\[
\frac 1 {\rho_n n^2} \biggl(\Qk{k}{\e,\A}-E_n\log\rho_n\biggr) = \sum_{1\le a \le b \le k} \left( \frac {\n{a}{b}} {\rho_n n^2}  \tau \Big( \frac{\o{a}{b}}{\rho_n\n{a}{b}} \Big) - \frac{\o{a}{b}}{\rho_n n^2}  \log \rho_n \right).  
\]
We use the Taylor expansion of the function $\tau$ given by
\begin{equation}
    \tau(\rho_n x) = \rho_n\gamma(x) + x\rho_n\log\rho_n +O(\rho_n^2x^2)
\end{equation}
with $\gamma(x)= x\log(x) -x$. For $1 \leq a \leq b \leq k$, we have that
\begin{equation}\label{eq:taylor_tau}
\tau\left( \frac{\o{a}{b}}{\n{a}{b}} \right) = \rho_n\gamma\left( \frac{\o{a}{b}}{\rho_n\n{a}{b}}\right) + \frac{\o{a}{b}}{\n{a}{b}}\log \rho_n + O\left(\rho_n^2\Big( \frac{\o{a}{b}}{\rho_n\n{a}{b}}\Big)^2\right).
\end{equation}
Observe that if $\o{a}{b}/\rho_n\n{a}{b}$ is uniformly upper bounded, then the last term of \eqref{eq:taylor_tau} is of order $O(\rho_n^2)$. Thus, we divide our analysis into two cases, depending on whether we can  bound the ratio $\o{a}{b}/\rho_n\n{a}{b}$ or not. To this end, for any $\e\in[k]^n$ and  $\delta \in (0,1)$, we define the set  
\[\mathcal{I}(\e,\delta) =\{(a,b):  1\leq a \leq b \leq k,\, \n{a}{b}(\e)\geq \sqrt{\delta} n^2\}.\]

Indeed, for $(a,b)\in \mathcal{I}(\e,\delta)$,  
we have by Lemma~\ref{lem:bernstein}, equations~\eqref{expected} and~\eqref{eq:def_u}, that almost surely, for all sufficiently large $n$,
\begin{multline*}
    \o{a}{b} \leq | \o{a}{b} - \E(\o{a}{b} \mid \Z) | + \E(\o{a}{b} \mid \Z) 
    \le \delta \rho_n n^2 + \E(\o{a}{b}\mid\Z) \\
    \le \delta \rho_n n^2 + \rho_n n^2 u_{ab}^S(R) 
    \leq   \rho_n n^2 (\delta+\sma \mu_{ab}(R)) , 
\end{multline*}
which recalling~\eqref{eq:nab_mu} leads to 
\[
\frac{\o{a}{b}}{\rho_n\n{a}{b}}\leq \sqrt{\delta} + \sma \le \sma +1.
\]
Thus, for $(a,b)\in \mathcal{I}(\e,\delta)$, we obtain $\frac{\o{a}{b}}{\rho_n\n{a}{b}}\in  [0,\sma +1]$  and we get 
\begin{equation}\label{eq:taylor_tau2}
 \frac{\n{a}{b}}{\rho_n n^2} \tau\left( \frac{\o{a}{b}}{\n{a}{b}} \right) = \frac{\n{a}{b}}{n^2} \gamma\left( \frac{\o{a}{b}}{\rho_n\n{a}{b}}\right) +\frac{\o{a}{b}}{\rho_n n^2}  \log \rho_n  + O\left(\rho_n\right).
\end{equation}

Furthermore, by adding and subtracting $ \frac{\n{a}{b}}{n^2}\gamma\left(\frac{u_{ab}^S(R)}{\mu_{ab}(R)}\right)$ and applying the triangular inequality, we bound  
\begin{equation}
\begin{split}
 \left| \frac{\n{a}{b}}{n^2}\gamma\left(\frac{\o{a}{b}}{\rho_n\n{a}{b}} \right) - \mu_{ab}(R)\gamma\left(\frac{u_{ab}^S(R)}{\mu_{ab}(R)}\right)\right| &\leq\frac{\n{a}{b}}{n^2} \left| \gamma\left(\frac{\o{a}{b}}{\rho_n\n{a}{b}} \right) -\gamma\left(\frac{u_{ab}^S(R)}{\mu_{ab}(R)}\right)\right| \\
 &\quad+ \left|\gamma\left(\frac{u_{ab}^S(R)}{\mu_{ab}(R)}\right)\right|\left| \frac{\n{a}{b}}{n^2} - \mu_{ab}(R)\right|\\
 &  \leq\frac{\n{a}{b}}{n^2} \left| \gamma\left(\frac{\o{a}{b}}{\rho_n\n{a}{b}} \right) -\gamma\left(\frac{u_{ab}^S(R)}{\mu_{ab}(R)}\right)\right| + \frac{c}{2n}.
\end{split}
\end{equation}
The last inequality follows from the fact that $\frac{u_{ab}^S(R)}{\mu_{ab}(R)}\in  [0,\sma]$, and $\gamma$ being continuous is bounded on any compact interval so that $|\gamma(x)|\leq c$, for $x\in [0,\sma]$,  together with \eqref{eq:bound_nab_mu}. 
Now similarly as in~\eqref{eq:bound_o_ratio_dense}, we get 
\begin{align}    
 \left| \frac{\o{a}{b}}{\rho_n\n{a}{b}} - \frac{u_{ab}^S(R)}{\mu_{ab}(R)}\right| 
\leq &  \frac  {n^2}{\n{a}{b}} \left[ \delta + \frac{\sma}{n} \right]
\leq \sqrt\delta + \frac{\sma}{n\sqrt\delta}.  
\end{align}
Moreover, as ${u_{ab}^S(R)}/{\mu_{ab}(R)}\in [0,\sma]$ and ${\o{a}{b}}/{\rho_n\n{a}{b}}\in  [0,\sma+1]$, using that $\gamma$ is 
uniformly continuous on the compact set  $[0,\sma+1]$, with a modulus of continuity denoted $\omega(\cdot)$, we get 
\begin{equation}
\frac{\n{a}{b}}{n^2} \left| \gamma\left(\frac{\o{a}{b}}{\rho_n\n{a}{b}} \right) -\gamma\left(\frac{u_{ab}^S(R)}{\mu_{ab}(R)}\right)\right| \leq \frac{\n{a}{b}}{n^2} \omega\left( \sqrt\delta + \frac{\sma}{n\sqrt\delta}\right) . 
\end{equation}
Thus, for $(a,b)\in \mathcal{I}(\e,\delta)$, we conclude that
\begin{equation}\label{eq:bound_inI}
\begin{split}
\biggl| \frac{\n{a}{b}}{\rho_n n^2}\tau\left( \frac{\o{a}{b}}{\n{a}{b}} \right)  - \frac{\o{a}{b}}{\rho_n n^2}\log \rho_n  - &
 \mu_{ab}(R)\gamma\left( \frac{u_{ab}^S(R)}{\mu_{ab}(R)} \right)\biggr|\\&\leq  
 \frac{\n{a}{b}}{n^2} \omega\left( \sqrt\delta + \frac{\sma}{n\sqrt\delta}\right) 
+ \frac{c}{2n} +O\left(\rho_n\right).
\end{split}
\end{equation}

Now, for $(a,b)\notin \mathcal{I}(\e,\delta)$, we cannot directly apply the Taylor expansion, since $\o{a}{b}/\rho_n\n{a}{b}$ is not necessarily uniformly bounded. In this case, we can write 
\begin{equation}\label{eq:bound_outI}
\begin{split}
\frac{\n{a}{b}}{\rho_n n^2}\tau\left( \frac{\o{a}{b}}{\n{a}{b}} \right)  - \frac{\o{a}{b}}{\rho_n n^2}\log \rho_n 
&= \frac{\o{a}{b}}{\rho_n n^2}\log\left( \frac{\o{a}{b}}{\rho_n\n{a}{b}}\right) 
+ \frac{ \n{a}{b}-\o{a}{b}} { \rho_n n^2 }\log\left( \frac{\n{a}{b}-\o{a}{b}}{\n{a}{b}}
\right)\\
& \leq \frac{\o{a}{b}}{\rho_n n^2}\log\left( \frac{\o{a}{b}}{\rho_ne\sma\n{a}{b}}\right) + \frac{\o{a}{b}}{\rho_n n^2}\log(e\sma)_+  \\
& \leq\frac{3\log(k+1)}{\rho_n n} + \sqrt{\delta}\sma\log(e\sma)_+ + \delta\log(e\sma)_+, 
\end{split}
\end{equation}
where the first inequality is obtained by dropping the last non-positive term 
and the second inequality uses  Lemma~\ref{lem:chernoff} combined with  $\o{a}{b}\leq \n{a}{b}\rho_n\sma+\delta\rho_n n^2$, by \eqref{eq:cond_mean} and  \eqref{expected},  and using  $\n{a}{b}\leq \sqrt{\delta} n^2$, for $(a,b)\notin \mathcal{I}(\e,\delta)$.
Moreover, for $(a,b)\notin \mathcal{I}(\e,\delta)$, $\n{a}{b}\leq \sqrt{\delta} n^2$ and using again that ${u_{ab}^S(R)}/{\mu_{ab}(R)}\in [0,\sma]$, we obtain 
\begin{equation}
\label{eq:bound_notin}
\begin{split}
\left| \sum_{(a,b)\notin  \mathcal{I}(\e,\delta)}\mu_{ab}(R)\gamma\left( \frac{u_{ab}^S(R)}{\mu_{ab}(R)} \right)\right|
&\leq c \sum_{(a,b)\notin  \mathcal{I}(\e,\delta) }\left( \frac{\n{a}{b}}{n^2} + \frac 1 {2n} \right)\\
&\leq  \frac{ck_0(k_0+1)}{2} \left( \sqrt\delta + \frac{1}{2n}\right),
\end{split}
\end{equation}
where again $|\gamma(x)|\leq c$ for $x\in [0,\sma]$.\\

By summing for all $(a,b)\in \mathcal{I}(\e,\delta)$ the bound \eqref{eq:bound_inI} and for all $(a,b)\notin \mathcal{I}(\e,\delta)$ the bound \eqref{eq:bound_outI} and adding and subtracting the term in \eqref{eq:bound_notin}, we conclude that 
\begin{equation}\label{eq:bound_QL_sparse}
\begin{split}
 &\frac{1}{\rho_n n^2}\biggl(\Qk{k}{\e,\A}-E_n\log\rho_n\biggr) \leq  \sum_{1\leq a \leq b \leq k} \mu_{ab}(R)
 \gamma\left( \frac{u_{ab}^S(R)}{\mu_{ab}(R)} \right)  \\
 & \quad +\frac{ck_0(k_0+1)}{2} \left( \sqrt\delta + \frac{1}{2n}\right) \\
& \quad + \omega\left( \sqrt\delta + \frac{\sma}{n\sqrt\delta}\right) 
+ \frac{ck_0(k_0+1)}{4n} +O\left(\rho_n\right) \\ 
 &\quad+ \frac{k_0(k_0+1)}{2}\left[ \frac{3\log(k_0+1)}{\rho_n n} + (\sqrt\delta\sma+\delta)\log(e\sma)_+ \right].
\end{split}
\end{equation}
Now, since $n\rho_n\to \infty$ as $n\to \infty$, and taking the limit first  when $n\to\infty$ and second when  $\delta$ tends to zero (which makes $\omega(\sqrt\delta + \sma/(n\sqrt\delta))$ go to zero), we obtain 
\begin{equation}
\limsup_{n\to\infty}\max_{\e\in[k]^n} \frac{1}{\rho_n n^2}\biggl(\Qk{k}{\e,\A}-E_n\log\rho_n\biggr) 
\leq \limsup_{n\to \infty}  \sup_{R\in\mathcal R_{k,k_0}(q_n)}\Phi_{\gamma,S}(R) , 
\end{equation}
almost surely, with the notation $q_n=(\n{a}{}(\Z)/n)_{a\in [k_0]}$. 
Combining this bound with the equivalent \eqref{eq:lim_sup_phi} where $\tau$ is replaced with $\gamma$,  and with the same argument as in the proof of Proposition~\ref{prop:unif_upper_dense} to get the supremum over the set $\mathcal R_{k,k_0}(\pi)$, we finally obtain 
\begin{equation}
\limsup_{n\to\infty}\max_{\e\in[k]^n} \frac{1}{\rho_n n^2}\biggl(\Qk{k}{\e,\A}-E_n\log\rho_n\biggr) 
\leq \sup_{R\in\mathcal R_{k,k_0}(\pi)} \Phi_{\gamma,S}(R) , 
\end{equation}
almost surely. 
Finally, for $k=k_0$ and $\e=\Z$, we have $R(\Z)=\Diag(q_n)\to\Diag(\pi)$  and for $\delta$ small enough, $(a,b)\in \mathcal{I}(\Z,\delta)$ almost surely, for $n$ large. Going back to~\eqref{eq:bound_inI} and using the continuity of $\Phi_{\gamma,S}$ concludes the proof.
\end{proof}

\begin{lemma}\label{lemma:ratio_underfitting1} Let the distribution of $(\Z,\A)$ be a SBM 
of order $k_0$ with parameters $(\pi,\rho_n S)\in \Theta^{k_0}$ and $\rho_n n \to \infty$. 
Then,
\begin{equation*}
\label{eq:lim_ratio_underfitting}
\begin{split}
\liminf_{n\rightarrow \infty} & \dfrac{1}{\rho_n n^2 } \biggl( \Qk{k_0}{\Z,\A} - \Qk{k_0-1}{\hz(k_0-1),\A} \biggr) >0.
\end{split}
\end{equation*}
almost surely.
\end{lemma}

\begin{proof}
We first consider the dense regime with $\rho_n=1$ and $P=S$ has all entries in $ [0,1]$.  We apply Proposition~\ref{prop:unif_upper_dense} with $k=k_0-1$. Since
$\hz(k_0-1)\in[k_0-1]^n$, we have almost surely
\begin{align*}
\limsup_{n\to\infty} \frac{1}{n^2}\Qk{k_0-1}{\hz(k_0-1),\A}
&\;\leq\;\limsup_{n\to\infty}\ \max_{\e\in[k_0-1]^n}\frac{1}{n^2}\Qk{k_0-1}{\e,\A}\\
&\;\leq\;\max_{R\in\mathcal R_{k_0-1,k_0}(\pi)}\Phi_{\tau,S}(R),
\end{align*}
On the other hand, the last
statement of Proposition~\ref{prop:unif_upper_dense} gives
$n^{-2}\Qk{k_0}{\Z,\A}\to\Phi_{\tau,S}(\Diag(\pi))=\frac12\sum_{1\leq a, b\leq k_0}\pi_a\pi_b\tau(S_{ab})$
almost surely. Consequently, almost surely,
\begin{equation*}
\begin{split}
\liminf_{n\to\infty} \frac{1}{n^2}\biggl(\Qk{k_0}{\Z,\A}&-\Qk{k_0-1}{\hz(k_0-1),\A}\biggr)\\
\;&\geq\;\Phi_{\tau,S}(\Diag(\pi))-\max_{R\in\mathcal R_{k_0-1,k_0}(\pi)}\Phi_{\tau,S}(R)\\
\;&=\;\Delta_\tau(k_0-1).
\end{split}
\end{equation*}
The function $\tau$ is strictly convex on $[0,1]$,  and by the
definition of the order of the model given in Section~\ref{defs}, the matrix $P=S$ has no two
identical rows. Then we apply Lemma~\ref{lem:jensen}(iii)  with $g=\tau$, $M=P=S$ and $k=k_0-1<k_0$
which gives $\Delta_\tau(k_0-1)>0$ and the strict lower bound is proved in the dense regime.
In the semi-sparse regime, we write
\begin{equation*}
\begin{split}
\frac{1}{\rho_n n^2}&\biggl(\Qk{k_0}{\Z,\A}-\Qk{k_0-1}{\hz(k_0-1),\A}\biggr)\\
&=\biggl(\frac{\Qk{k_0}{\Z,\A}}{\rho_n n^2}-\frac{ E_n\log\rho_n}{\rho_n n^2}\biggr)
-\biggl(\frac{\Qk{k_0-1}{\hz(k_0-1),\A}}{\rho_n n^2}-\frac{E_n\log\rho_n}{\rho_n n^2}\biggr).
\end{split}
\end{equation*}
By Proposition~\ref{prop:unif_upper_sparse} applied to $k=k_0-1$, the second bracket has almost
surely a $\limsup$ bounded by $\max_{R\in\mathcal R_{k_0-1,k_0}(\pi)}\Phi_{\gamma,S}(R)$, uniformly over
$[k_0-1]^n$ and hence also at $\hz(k_0-1)$. The first bracket converges almost surely to
$\Phi_{\gamma,S}(\Diag(\pi))$.  Therefore, almost
surely,
\begin{equation*}
\begin{split}
\liminf_{n\to\infty}\frac{1}{\rho_n n^2}\biggl(\Qk{k_0}{\Z,\A}&-\Qk{k_0-1}{\hz(k_0-1),\A}\biggr)\\
&\;\geq\;\Phi_{\gamma,S}(\Diag(\pi))-\max_{R\in\mathcal R_{k_0-1,k_0}(\pi)}\Phi_{\gamma,S}(R)\\
&\;=\Delta_\gamma(k_0-1)\\
&\;>\;0,
\end{split}
\end{equation*}
by Lemma~\ref{lem:jensen}(iii), since
$\gamma$ is
strictly convex on $[0,\infty)$ and $S$ has no two identical rows. 
This concludes the proof of Lemma~\ref{lemma:ratio_underfitting1}.
\end{proof}

\begin{remark}
    \label{rem:not_convex}
Let us illustrate that the function $\Phi_{\tau,P}$ is not convex on the set of matrices $\mathcal{R}_{k_0-1,k_0}(q)$, contrarily to what is claimed in Lemma A.2 from \cite{wang2017likelihood}. More precisely, these authors use that its maximizer is attained at the vertices of the convex polyhedron $\mathcal{R}_{k_0-1,k_0}(q)$, which would be a consequence of the convexity, but appears to be false. 
Let us denote $\mathcal{R}^{\text{vert}}_{k_0-1, k_0}(q)$ the set of vertices of that convex set. It is the set of matrices $R\in \mathbb{R}_{(k_0-1)\times k_0}$ that contain exactly one non-zero entry per column. In other words these points correspond to any merging of the $k_0$ communities. 
Now, let us exhibit an example where the convexity is not satisfied. 
Indeed, taking $k_0=3$, the matrix  
\[P = 
\begin{pmatrix}
0.834  & 0.264  & 0.721 \\
0.264  & 0.931  & 0.779 \\
0.721  & 0.779  & 0.161
\end{pmatrix}
\]
and vector  $q = (0.6, 0.2, 0.2)$, there are only 4 different matrices (up to a relabeling of their rows, which has no impact) in $\mathcal{R}^{\text{vert}}_{2,3}(q)$, which are 
\[
\begin{pmatrix}
     0.6 &  0.2  & 0 \\
     0  &  0 & 0.2
\end{pmatrix} ; 
\begin{pmatrix}
     0.6 &  0  & 0.2 \\
     0  &  0.2 & 0
\end{pmatrix} ; 
\begin{pmatrix}
     0 &  0.2  & 0.2 \\
     0.6  &  0 & 0
\end{pmatrix} ;
\begin{pmatrix}
     0.6 &  0.2  & 0.2 \\
     0  &  0 & 0
\end{pmatrix}.
\]
We can numerically compute that the highest value of $\Phi_{\tau,P}$ at the 4 points  of $\mathcal{R}^{\text{vert}}_{2,3}(q)$ equals -0.29231575. However, considering the  matrix 
\[
R^\star =
\begin{pmatrix}
     0.6 &  0  & 0.16 \\
     0  &  0.2 & 0.04 
\end{pmatrix}
\]
in the set $\mathcal{R}_{2,3}(q)$ (but not a vertex point of this set), we get that  $\Phi_{\tau,P}(R^\star)=-0.29170324 $ is a higher value than any of the 4 values obtained in $\mathcal{R}^{\text{vert}}_{2,3}(q)$. This proves that the function $\Phi_{\tau,P}$ is not convex. 
\end{remark}

\section*{Acknowledgments}
We thank Christine Keribin for exhibiting the counter-example from Remark~\ref{rem:not_convex} that shows that the limiting normalized joint likelihood is not a convex function. 

\section*{Funding}
This work has been supported by the São Paulo Research Fondation, (FAPESP's projects 2023/05857-9, 2023/13453-5, 2025/08655-3 and 2025/27064-6), Brazilian National Council for Scientific and Technological Development  (CNPq  project 441884/2023-7), Brazilian Federal Agency for Support and Evaluation of Graduate Education (CAPES-MATH-AMSUD project 88881.179479/2025-01) and by \emph{Fondation Sciences Mathématiques de Paris}. FL is partially supported by a CNPq’s research fellowship (305688/2025-1).

\section*{Statement on AI use}
Generative AI tools were used to assist with text editing and verifying mathematical calculations and derivations. All scientific content was edited by the authors, who take full responsibility for
the final manuscript.


\bibliographystyle{chicago}
\bibliography{references}

\end{document}